\documentclass[11pt]{article}
\usepackage{amssymb, amsmath, amsthm, amsxtra, xspace}
\usepackage{hyperref}
\hypersetup{hidelinks,
pdftitle={Asymptotics of the mean Minkowski functionals of Gaussian excursions},
pdfauthor={Evgeny Spodarev and Dmitry Zaporozhets}}

\newcommand{\Var}{\mathop{\rm Var}\nolimits}

\newcommand{\Int}{\mathop{\rm int}\nolimits}
\newcommand{\seq}[2]{#1_1,\dotsc,#1_#2}
\newcommand{\I}{\mathbb{I}}

\newtheorem{theorem}{Theorem}[section]
\newtheorem{lemma}{Lemma}[section]
\newtheorem{proposition}{Proposition}[section]

\newtheorem{definition}{Definition}[section]
\newtheorem{corollary}{Corollary}[section]
\newtheorem{remark}{Remark}[section]

\renewcommand{\le}{\leqslant}
\renewcommand{\ge}{\geqslant}
\renewcommand{\P}{\mathbb{P}\,}
\newcommand{\E}{\mathbb{E}\,}

\newcommand{\Rd}{\mathbb{R}^{d}}
\newcommand{\R}{\mathbb{R}}

\newcommand{\cov}{\mbox{\rm Cov}\,}

\newcommand{\tr}{\mbox{\rm tr}}

\newcommand{\Hm}{\mathcal{H}}                 
\newcommand{\Sph}{\mathbb{S}^{d-1}}           
\newcommand{\Simp}{\Delta}                    
\newcommand{\relint}{\mathop{\rm relint}\nolimits}
\newcommand{\ang}{\gamma}
\newcommand{\Fl}{\mathcal{F}}
\newcommand{\bfe}{\mathbf{e}}
\newcommand{\Id}{\mathrm{Id}}

\allowdisplaybreaks
\title{\bf Asymptotics of the mean Minkowski functionals of Gaussian excursions}
\author{\bf{Evgeny Spodarev\footnote{Ulm University, Institute of Stochastics, 89069 Ulm, Germany.},
Dmitry Zaporozhets\footnote{St.\,Petersburg Department of Steklov Mathematical Institute, Russia.} }}
\date{}

\begin{document}
\maketitle

\begin{abstract}
Let $X$ be a centred Gaussian random field with a.s.\ twice continuously differentiable paths on a
neighbourhood of $F=\prod_{j=1}^d[0,a_j]\subset\Rd$, and let $A_u=\{t\in F:X(t)\ge u\}$ be its excursion set
over the level $u$. The paper yields the asymptotics, as $u\to\infty$, of the mean Euclidean intrinsic
volumes $\E V_j(A_u)$, $j=0,\dots,d$, i.e.\ of the mean Minkowski functionals of $A_u$, under the
assumptions that $(X(t),\nabla X(t))$ is nondegenerate for each $t\in F$ and that the standard deviation
$\sigma$ attains its unique maximum over $F$ at the vertex $0$ with $\sigma_i'(0)<0$ for all $i$, where
$\sigma_i'$ denotes the $i$th partial derivative. Namely, with $b=-\nabla\log\sigma(0)$ and the simplex
$\Simp(b)=\{s\in\R_+^d:\langle b,s\rangle\le1\}$ it is shown that
\[
\E V_j(A_u)=j!\,\sigma^{2j}(0)V_j(\Simp(b))\,u^{-2j}
\bar\Phi(u/\sigma(0))\,[1+O(u^{-2})],\qquad u\to\infty,
\]
where $\bar\Phi$ is the standard normal tail. The constants are given explicitly in terms of Gaussian
orthant probabilities, and the relative error is bounded in terms of the parameters of the field.
Moreover, for fixed $w>0$ the conditional excursion sets at $X(0)=u+w/u$ satisfy $u^2A_u\to w\Simp(b)$
almost surely in the Hausdorff metric under the Gaussian regression coupling, i.e.\ the high-level
geometry of $A_u$ is deterministic up to scale. The proofs use the Steiner formula for sets of positive
reach localised on the strata of $A_u$, Kac--Rice formulae on the faces of $F$ and Laplace's method.
\medskip

\noindent\emph{Keywords:} Gaussian random field, excursion set, intrinsic volume, Euler characteristic,
Kac--Rice formula, high-level asymptotics.

\noindent\emph{MSC 2020:} Primary 60G60, 60D05. Secondary 60G15, 52A22.
\end{abstract}

\section{Introduction} \label{sect:Intro}

Let $X=\{X(t),\,t\in M\}$ be a real--valued Gaussian random field with a.s.\ smooth paths on a compact set
$M\subset\Rd$, and let
$$
A_u=A_u(X,M)=\{t\in M:\,X(t)\ge u\}
$$
be its excursion set over the level $u$. The geometry of $A_u$ for large $u$ is a classical subject of
the theory of random fields, cf.\ the monographs of R.~J. Adler (1981) \cite{Ad81} and of R.~J. Adler
and J.~E. Taylor (2007) \cite{AT07}. The single most studied characteristic of $A_u$ is its
Euler--Poincar\'e characteristic $V_0(A_u)$, due to the so-called \emph{Euler--Poincar\'e heuristic}:
under the hypotheses of the results cited below, one has the bound
\begin{equation}\label{EulerPoinHeur}
\left| \P\left(\sup_{t\in M} X(t)>u \right)-\E\, V_0 \left(A_u(X,M)\right) \right|
\le c_0\exp\left\{-\frac{u^2}2\left(\frac1{\sigma^2_{\max}}+\alpha\right)\right\}
\end{equation}
for all $u\ge u_0$, where $\sigma^2_{\max}=\sup_{t\in M}\Var X(t)$ and $c_0,\alpha,u_0$ are positive
constants, i.e.\ the mean Euler characteristic approximates the excursion probability with an error which is
exponentially smaller than the approximation itself. The main problem is to identify the class of Gaussian
fields satisfying \eqref{EulerPoinHeur}. It is known that smooth centred unit-variance
Gaussian fields on locally convex stratified manifolds satisfy this relation when the critical variance is finite, under the
nondegeneracy assumptions of J.~Taylor, A.~Takemura and R.~J. Adler (2005) \cite[Theorem~4.3]{TTA05},
see also \cite[Theorem~14.3.3]{AT07}. For bounds based on Rice formulae we refer to the book of
J.-M. Aza\"is and M. Wschebor (2009) \cite[Chapt.~8]{AW09}. For asymptotics of excursion probabilities of Gaussian fields with nonconstant variance
by the double-sum method, see V.~I. Piterbarg (1996) \cite{Pi96}. J.-M. Aza\"is and C. Delmas (2002)
\cite{AD02} obtained expansions for unit-variance fields by the Rice method. For smooth
fields with nonconstant variance on boxes, the Euler--Poincar\'e heuristic was recently established by
D. Cheng (2024) \cite[Theorems~3.1 and~3.3]{dC24} (here and below we use the numbering of
\href{https://arxiv.org/abs/2309.05627v1}{arXiv:2309.05627v1}). Under the hypotheses of those theorems, if the
variance has a unique maximum at a vertex and all inward derivatives there are nonzero, the sum in
Theorem~3.3 of \cite{dC24} reduces to the marginal tail at the vertex, cf.\ \cite[Theorem~8.3]{dC24}.

\subsection{Mean Minkowski functionals of excursion sets}\label{ss:introLK}

The Euler characteristic is one member of the family of $d+1$
\emph{Minkowski functionals} (intrinsic volumes) $V_0,V_1,\dots,V_d$. By Hadwiger's
characterisation theorem they span the space of continuous rigid-motion-invariant
valuations on compact convex sets, cf.\ \cite[Theorem~14.4.6]{SW08} and \cite[Chapt.~6]{rS14}. With the
normalisation given by the Steiner formula \eqref{eq:Steiner} below, $V_d$ is the Lebesgue measure,
$V_{d-1}$ is one half of the boundary area, $V_1$ is proportional to the mean width and $V_0$ is the
Euler--Poincar\'e characteristic. Whereas the mean Euler characteristic of $A_u$ is well understood,
the remaining mean Minkowski functionals $\E V_j(A_u)$, $1\le j\le d$, have been treated mainly for
fields with constant variance by means of the Gaussian kinematic formula recalled below. We determine
the leading asymptotics of $\E V_j(A_u)$ as $u\to\infty$ for all $j=0,\dots,d$ in the case of a
nonconstant variance.

Namely, let $X$ be a centred unit-variance Gaussian field on a compact stratified $\mathcal C^2$
manifold $M$. Under the smoothness and nondegeneracy assumptions of J.~E. Taylor and R.~J. Adler (2009)
\cite[Theorem~4.1]{TA09} (see also \cite[Theorem~15.9.4]{AT07}), the Gaussian kinematic formula in the
metric induced by $X$ reads
$$
\E\,\mathcal{L}_j\big(A_u(X,M)\big)=\sum_{k=0}^{\dim M-j}\binom{k+j}{j}\,\frac{\omega_{k+j}}{\omega_k\omega_j}\,
(2\pi)^{-k/2}\,\mathcal{L}_{k+j}(M)\,\mathcal{M}^\gamma_k\big([u,\infty)\big),
$$
where \(\mathcal L_j\) denotes the Lipschitz--Killing curvature in the
induced metric, \(\omega_j\) is the volume of the unit ball in \(\R^j\) and
\(\mathcal M^\gamma_k\) is the \(k\)th Gaussian Minkowski functional of the
excursion interval. The case $j=0$ was obtained by J.~E. Taylor (2006) \cite[Theorem~4.1]{Ta06}; see also
\cite[Theorem~15.9.5]{AT07}.

In our setting the variance is nonconstant and the intrinsic volumes are Euclidean, so that the
Gaussian kinematic formula does not apply directly. Roughly speaking, the leading terms come from the
faces of the box meeting at the variance maximum and from the corresponding strata of the level surface
$\{X=u\}$.

\subsection{Results of the present paper}\label{ss:introOur}

The main result of the present paper is the following. Let $X$ be a centred Gaussian field with
a.s.\ $\mathcal{C}^2$ paths on a neighbourhood of the parallelepiped $F=\prod_{j=1}^d[0,a_j]$. Assume that
$(X(t),\nabla X(t))$ is nondegenerate for every $t\in F$ and that the standard deviation $\sigma$ attains
its unique maximum over $F$ at the vertex $0$ with $\sigma_i'(0)=\partial\sigma(0)/\partial t_i<0$ for
every $i$. Put
$$
b=-\nabla\log\sigma(0)\in(0,\infty)^d,\qquad
\Simp(b)=\big\{s\in\R_+^d:\ \langle b,s\rangle\le1\big\} .
$$
Thus $\Simp(b)$ is the simplex with vertices $0,\bfe_1/b_1,\dots,\bfe_d/b_d$. By Theorem~\ref{thm:main},
for every $j=0,1,\dots,d$,
$$
\E V_j(A_u)=j!\ \sigma^{2j}(0)\,V_j\big(\Simp(b)\big)\ u^{-2j}\ \bar\Phi\Big(\frac u{\sigma(0)}\Big)
\ \big[1+O(u^{-2})\big],\qquad u\to+\infty .
$$
Theorem~\ref{thm:quant} bounds the relative error in terms of the parameters of the field,
Lemma~\ref{lem:cj} expresses $V_j(\Simp(b))$ through the measures of the faces of $\Simp(b)$ and
Gaussian orthant probabilities, and Corollaries~\ref{cor:j0}, \ref{cor:jd1} and \ref{cor:jd} give the
mean Euler characteristic, boundary area and volume, respectively. Interestingly enough, the leading
constants depend on the field only through $\sigma(0)$ and the vector $b$ of logarithmic derivatives of
$\sigma$ at the vertex.

Proposition~\ref{prop:shape} describes the limiting shape of the excursion set. Namely, conditionally
on $X(0)=u+w/u$ and after the rescaling $t\mapsto u^2t$, the excursion set converges in the Hausdorff
metric to $w\Simp(b)$ under the regression coupling, whereas conditionally on $X(0)>u$ the excess
$u(X(0)-u)$ is asymptotically exponential with mean $\sigma^2(0)$. Thus the high-level geometry described
by the regression limit is deterministic up to scale. To prove Theorem~\ref{thm:main}, we use the
stratified Steiner formula of Lemma~\ref{lem:decomp}: its $j$-dimensional strata give the leading
contribution to $V_j(A_u)$, and the resulting face integrals are evaluated by means of the Kac--Rice
formula of Lemma~\ref{lem:KR} (for its one-dimensional origins, see \cite{Kac43,Rice45}) and a version of Laplace's method with a varying integrand,
Lemma~\ref{lem:lap}.

The paper is organised as follows. In Section~\ref{sect:prelim}, the notation for the random field is
fixed and the facts on Minkowski functionals needed in the sequel are recalled, including the stratified
Steiner formula \eqref{eq:stratSteiner}. Section~\ref{sect:results} contains the statements of the main
results. Section~\ref{sect:aux} collects the auxiliary results: the strengthened Laplace lemma, the
Kac--Rice formula on a face and the conditional moment estimates. In Section~\ref{sect:proofs}, the main
theorem and its corollaries are proved, and Section~\ref{sect:shape} proves the limit shape
proposition. Section~\ref{sect:num} contains a numerical illustration, and Section~\ref{sect:open}
discusses second-order terms as well as the configurations left open.

\section{Preliminaries}\label{sect:prelim}

\subsection{The random field}\label{ss:field}

Consider the parallelepiped
$$
F=\prod_{j=1}^d[0,a_j]
$$
in $\Rd$, $d\ge1$, where $\seq a d$ are positive real numbers, and let $X=\{X(t),\,t\in F\}$ be a centred
Gaussian random field with variance $\sigma^2(t)$, defined on a probability space
$(\Omega,\mathcal{A},\P)$. Assuming that $X\in\mathcal{C}^2(F)$ a.s., let $X_i',\sigma_i'$ denote the partial
derivatives of $X,\sigma$ with respect to the $i$-th variable, let
$X_{ij}''=\partial^2X/\partial t_i\partial t_j$, and let $X''=(X_{ij}'')_{1\le i,j\le d}$ be the Hessian
matrix of $X$. Put $\nabla X=(X_1',\dots,X_d')^\top$ and
$$
Z=(X,\nabla X)^\top ,
$$
so that $\{Z(t),\,t\in F\}$ is a centred Gaussian $(d+1)$--vector field; let $\Sigma(t)$ be its covariance
matrix and $\Lambda(t)=\big(\E X_i'(t)X_l'(t)\big)_{i,l}$ the covariance matrix of $\nabla X(t)$. Denote by
$\Phi$ the distribution function of the standard normal law, by $\varphi=\Phi'$ its density, and put
$\bar\Phi=1-\Phi$; recall the Mills ratio bounds (cf.\ \cite[Lemma~VII.1.2]{Fe68})
\begin{equation}\label{eq:mills}
\Big(\frac1z-\frac1{z^3}\Big)\varphi(z)\ \le\ \bar\Phi(z)\ \le\ \frac{\varphi(z)}z ,\qquad z>0 .
\end{equation}
For an absolutely continuous random vector $\xi$ we write $p_\xi$ for its density. Finally
$$
A_u=A_u(X,F)=\{t\in F:\,X(t)\ge u\}
$$
is the excursion set of $X$ in $F$ over the level $u$.

In the sequel, it is convenient to index the faces of $F$ by pairs. Namely, let $I\subseteq\{1,\dots,d\}$
be the set of \emph{free} coordinates and let
$\varepsilon=(\varepsilon_k)_{k\notin I}\in\{0,1\}^{\{1,\dots,d\}\setminus I}$; the corresponding
\emph{open face} is
$$
J=J(I,\varepsilon)=\big\{t\in F:\ t_k=\varepsilon_ka_k\ (k\notin I),\ \ 0<t_i<a_i\ (i\in I)\big\},
$$
of dimension $\dim J=|I|$. There are $3^d$ such faces; they are pairwise disjoint and their union is $F$.
Exactly $2^d$ of them contain the origin in their closure, namely those with $\varepsilon\equiv0$; for
these we write
$$
F_I=\big\{t\in F:\ t_k=0\ (k\notin I)\big\}=\prod_{i\in I}[0,a_i]\times\{0\}^{\{1,\dots,d\}\setminus I},
$$
so that $\relint F_I=J(I,0)$. For $I\ne\emptyset$, denote by $\Pi_I$ the orthogonal projection of $\Rd$
onto $\mathrm{span}\{\bfe_i:i\in I\}$, where $\bfe_1,\dots,\bfe_d$ is the standard basis of $\Rd$, and
write
$$
\nabla_IX=\Pi_I\nabla X=(X_i')_{i\in I},\qquad X_I''=\big(X_{il}''\big)_{i,l\in I}
$$
for the gradient and the Hessian of the restriction of $X$ to a face with free set $I$. Finally, for
$J=J(I,\varepsilon)$ put
$$
\nu_k(J)=(2\varepsilon_k-1)\,\bfe_k,\qquad k\notin I ,
$$
which is the outer unit normal of $F$ at the facet $\{t_k=\varepsilon_ka_k\}$; for $\varepsilon\equiv0$ one has
$\nu_k=-\bfe_k$.

Restriction to $F$ gives a random element of $\mathcal C^2(F)$. Taking limits of finite differences,
one sees that $X$ and its derivatives through order two are jointly Gaussian. These fields are
continuous on $F$, and their suprema have finite moments of all orders by the Borell--TIS inequality
\cite[Theorems~2.1.1 and~2.1.2]{AT07}. In the sequel, derivatives up to the boundary are taken from the
neighbourhood or, equivalently, as one-sided derivatives on $F$.

\begin{lemma}\label{lem:sigmaC1}
If $X$ has a.s.\ $\mathcal{C}^r$ paths on $F$, $r=1$ or $2$, then $\sigma^2$ is of class
$\mathcal{C}^r$ on $F$. On the set where $\sigma>0$, $\sigma$ is of the same class and
\begin{equation}\label{eq:covXgrad}
\cov\big(X(t),\nabla X(t)\big)=\sigma(t)\nabla\sigma(t).
\end{equation}
\end{lemma}

\begin{proof}
The derivatives of $X^2$ through order $r$ are sums of products of derivatives of $X$, and the
products of their suprema are integrable by the Cauchy--Schwarz inequality and the Gaussian
supremum bound. Hence dominated convergence, applied to the difference quotients of $X^2$ and, for
$r=2$, to those of $XX_i'$, gives $\partial_i\sigma^2(t)=2\E[X(t)X_i'(t)]$ and, for $r=2$,
\[
\partial_{il}\sigma^2(t)=2\E[X_i'(t)X_l'(t)+X(t)X_{il}''(t)].
\]
These functions are continuous by the same domination argument. Taking the square root on the set
where $\sigma^2>0$ yields \eqref{eq:covXgrad}, and the proof is complete.
\end{proof}

\begin{remark}\label{rem:sigmapos}
The hypothesis $\sigma>0$ cannot be dispensed with. Indeed, for $d=1$, $F=[0,2]$ and $X(t)=(t-1)\xi$
with $\xi\sim N(0,1)$ one has $X\in\mathcal{C}^\infty$ a.s.\ and $\sigma^2(t)=(t-1)^2\in\mathcal{C}^\infty$,
but $\sigma(t)=|t-1|$ is not differentiable at $t=1$. In the situation of Theorem~\ref{thm:main}, the
nondegeneracy of $Z(t)$ forces $\sigma>0$ on $F$, and hence, by the compactness of $F$ and the
continuity of $\sigma$,
\begin{equation}\label{eq:siglow}
\sigma_-:=\min_{t\in F}\sigma(t)>0 .
\end{equation}
\end{remark}

\subsection{Minkowski functionals}\label{ss:Mink}

Let us recall the facts on intrinsic volumes which are used in the sequel. Let
$B^d=\{x\in\Rd:\|x\|\le1\}$, $\Sph=\partial B^d$, and let $\omega_k=\pi^{k/2}/\Gamma(\frac k2+1)$ be
the volume of the unit ball in $\R^k$, so that $\Hm^{k-1}(\mathbb{S}^{k-1})=k\omega_k$; here and below
$\Hm^k$ is the $k$--dimensional Hausdorff measure. For a nonempty compact convex set $K\subset\Rd$ the
\emph{intrinsic volumes} $V_0(K),\dots,V_d(K)$ are defined by the \emph{Steiner formula}
\begin{equation}\label{eq:Steiner}
\Hm^d\big(K\oplus\varepsilon B^d\big)=\sum_{j=0}^d\varepsilon^{\,d-j}\omega_{d-j}V_j(K),\qquad
\varepsilon>0,
\end{equation}
where $\oplus$ denotes Minkowski addition, cf.\ \cite[(14.5), (14.6)]{SW08} or \cite[Chapt.~4]{rS14}.
They are the classical Minkowski functionals up to normalisation; namely, in terms of the
quermassintegrals $W_j$ one has $V_j=\binom djW_{d-j}/\omega_{d-j}$. The functionals $V_j$ are
homogeneous of degree $j$, i.e.\
\begin{equation}\label{eq:homog}
V_j(\lambda K)=\lambda^jV_j(K),\qquad\lambda>0,
\end{equation}
motion invariant, monotone and continuous on convex bodies, and \emph{additive}, i.e.\
$V_j(K\cup L)+V_j(K\cap L)=V_j(K)+V_j(L)$ whenever $K,L,K\cup L$ are convex; this allows a unique additive
extension to the convex ring. Moreover,
$V_d=\Hm^d$, $V_0(K)=1$ for a nonempty compact convex $K$, $V_j(B^d)=\binom dj\omega_d/\omega_{d-j}$ and
\begin{equation}\label{eq:Vdm1}
V_{d-1}(A)=\tfrac12\,\Hm^{d-1}(\partial A)
\end{equation}
for the full-dimensional sets of positive reach with transverse smooth boundary strata considered
below. The extension of $V_j$ to sets of positive reach is given by the local Steiner formula of
H. Federer (1959) \cite{hF59}, and $V_0$ is the Euler characteristic on these sets. We set
$V_j(\varnothing)=0$.

For a full-dimensional polytope $P\subset\Rd$ the intrinsic volumes are given by the so-called
\emph{external angle formula}
\begin{equation}\label{eq:extangle}
V_j(P)=\sum_{G\in\Fl_j(P)}\ang(G,P)\,\Hm^j(G),\qquad j=0,1,\dots,d,
\end{equation}
where $\Fl_j(P)$ is the set of $j$--dimensional faces of $P$ and
\begin{equation}\label{eq:extangle2}
\ang(G,P)=\frac{\Hm^{d-j-1}\big(N(G,P)\cap\Sph\big)}{(d-j)\,\omega_{d-j}}
\end{equation}
is the normalised \emph{external angle} of $P$ at $G$ for $0\le j\le d-1$; for $j=d$ we use the
convention $\ang(P,P)=1$. Here
$N(G,P)=\{v\in\Rd:\langle v,x-y\rangle\le0\ \forall x\in P,\ y\in\relint G\}$ is the normal cone of $P$ at
$G$, i.e.\ a closed convex cone of dimension $d-j$ contained in the orthogonal complement of the direction
space of $G$, cf.\ \cite[(14.10) and p.~607]{SW08}. Since the normal cones at the vertices of $P$ tile
$\Rd$, formula \eqref{eq:extangle} with $j=0$ reduces to $V_0(P)=1$.

If $C=\mathrm{cone}(v_1,\dots,v_n)$ is a simplicial cone in an $n$--dimensional subspace $L$, spanned by
unit vectors $v_1,\dots,v_n$ with Gram matrix $G=(\langle v_i,v_l\rangle)_{i,l}$, then its normalised solid
angle is a Gaussian orthant probability, namely
\begin{equation}\label{eq:angleGauss}
\frac{\Hm^{n-1}(C\cap\Sph)}{n\,\omega_n}=\P\big(\zeta_1\ge0,\dots,\zeta_n\ge0\big),
\quad \zeta\sim N\big(0,G^{-1}\big) ,
\end{equation}
where $L$ is identified isometrically with $\R^n$. Indeed, a standard Gaussian vector $\xi$ in $L$ lies
in $C$ precisely when its coordinate vector $\zeta=V^{-1}\xi$ in the basis $V=(v_1,\dots,v_n)$ is
nonnegative, and the law of $\zeta$ is $N(0,(V^\top V)^{-1})$. For related cone probabilities in the
case of regular spherical simplices, see Z. Kabluchko and D. Zaporozhets (2020)
\cite[Proposition~1.1 and Theorem~1.3]{KZ20}.

We shall use the following form of the Steiner formula. Let $A$ be a compact set given locally
by finitely many inequalities $g_i\ge0$ with $g_i$ of class $\mathcal{C}^2$ and with the
gradients of the active constraints linearly independent. Assume that the boundary of $A$ is
partitioned into finitely many strata by the active constraints, as will be the case for
$A_u$. By the implicit function theorem, the tangent cone of $A$ at $x\in\partial A$ is the
intersection of the half-spaces $\langle\nabla g_i(x),v\rangle\ge0$ over the active constraints.
Its polar $N(x,A)$ is generated by the vectors $-\nabla g_i(x)$ for the same indices.

Let us first show that $A$ has positive reach. In a neighbourhood with independent active gradients,
the coefficients of a vector $\nu$ in a cone of active outward normals have a sum bounded by a
constant times $\|\nu\|$. Hence Taylor's formula for the constraints gives
$\langle\nu,y-x\rangle\le K\|y-x\|^2$ for $y\in A$ near $x$ and unit $\nu\in N(x,A)$.
One obtains a uniform bound by taking a finite cover of $\partial A$ by charts, shrunk
so that the gradients of the constraints active at the centre remain linearly independent
throughout the chart and the constraints inactive at the centre remain strict there; the
active set at any boundary point of the chart is then a subset of that at the centre. Pairs of points
a fixed distance apart satisfy the same bound after increasing $K$. Furthermore, a nearest point $x$
of a point $z$ outside $A$ satisfies $z-x\in N(x,A)$ by the tangent cone condition. If
$\|z-x\|<(2K)^{-1}$, then for $y\ne x$ in $A$ one gets
\[
\|z-y\|^2-\|z-x\|^2\ge(1-2K\|z-x\|)\|y-x\|^2>0.
\]
The same inequality shows that $x$ is the unique nearest point of $x+r\nu$ for these $r$, i.e.\
$A$ has reach at least $(2K)^{-1}$. It follows that the intrinsic volumes of $A$ have the representation
\begin{multline}\label{eq:stratSteiner}
V_j(A)=\frac1{(d-j)\,\omega_{d-j}}\sum_{S}\ \int_S\ \int_{N(x,A)\cap\Sph}\\
\times\,e_{\dim S-j}\big(\kappa^S_1(x,\nu),\dots,\kappa^S_{\dim S}(x,\nu)\big)\,
\Hm^{d-1-\dim S}(d\nu)\,\Hm^{\dim S}(dx)
\end{multline}
for $j=0,1,\dots,d-1$, the sum being over the strata $S$ of $\partial A$; for $j=d$ one has simply
$V_d(A)=\Hm^d(A)$, the coefficient of $\varepsilon^0$ in \eqref{eq:Steiner}, which may be regarded as the
contribution of the open stratum $\Int A$. Here $\kappa^S_i(x,\nu)$ are the principal curvatures of $S$ at
$x$ with respect to the normal direction $\nu$, taken with the sign convention
$\mathcal S_\nu(v)=P_{T_xS}D_v\nu$, where $\nu$ is extended to an arbitrary normal vector field along
$S$ (the tangential projection does not depend on the extension), so that they are nonnegative
when $A$ is convex; $e_l$ is the $l$-th elementary symmetric polynomial, and $e_l\equiv0$ for $l<0$ or
$l>\dim S$.

Formula \eqref{eq:stratSteiner} is nothing else but the Steiner formula localised on the strata.
Indeed, the map $(x,\nu,r)\mapsto x+r\nu$, $x\in S$, $\nu\in N(x,A)\cap\Sph$, $r\in(0,\varepsilon)$,
parametrises the $\varepsilon$--neighbourhood of $A$ outside $A$ bijectively for $\varepsilon$
sufficiently small, and its Jacobian equals $r^{\,d-1-\dim S}\det(\Id+r\,\mathcal{S}^S_\nu)$, where
$\mathcal{S}^S_\nu$ is the shape operator of $S$ in the direction $\nu$; hence
\begin{multline*}
\Hm^d\big(A\oplus\varepsilon B^d\big)-\Hm^d(A)\\
=\sum_S\int_S\int_{N(x,A)\cap\Sph}\int_0^\varepsilon
r^{\,d-1-\dim S}\sum_{l=0}^{\dim S}r^{\,l}e_l\big(\kappa^S(x,\nu)\big)\,dr\\
\times\,\Hm^{d-1-\dim S}(d\nu)\,\Hm^{\dim S}(dx),
\end{multline*}
and collecting the powers $\varepsilon^{\,d-j}$, i.e.\ $l=\dim S-j$, and comparing with the
Steiner polynomial of \cite{hF59}, which has the form
\eqref{eq:Steiner} for
$0<\varepsilon<\mathrm{reach}(A)$, gives \eqref{eq:stratSteiner}. Two special cases will be used constantly.
\begin{itemize}
\item If $S$ is flat, all its principal curvatures vanish. Thus, $S$ contributes to $V_j(A)$
only if $\dim S=j$.
\item If $\dim S=j$, then $e_0=1$ and the contribution is $\int_S\ang(x)\,\Hm^j(dx)$,
where $\ang(x)=\Hm^{d-j-1}(N(x,A)\cap\Sph)/((d-j)\omega_{d-j})$.
For a constant normal cone this reduces to $\ang\Hm^j(S)$. For a simple
polytope, the normal cone is constant on each face and the active gradients
are independent, so that \eqref{eq:stratSteiner} gives \eqref{eq:extangle}.
\end{itemize}
Finally, if $S$ is contained in an affine subspace $E$, then $\kappa^S_i(x,\nu)$ depends on $\nu$ only
through its orthogonal projection onto the direction space of $E$; in particular, $\kappa^S(x,\nu)=0$ for
$\nu\perp E$.

\section{Main results}\label{sect:results}

\begin{definition}\label{def:simplex}
Assume that $\sigma$ is differentiable at the origin with $\sigma(0)>0$ and $\sigma_i'(0)<0$ for
$i=1,\dots,d$, and put
\begin{equation}\label{eq:b}
b=(b_1,\dots,b_d)^\top,\qquad b_i=-\frac{\sigma_i'(0)}{\sigma(0)}>0 ,
\end{equation}
so that $b=-\nabla\log\sigma(0)$. Let
\begin{equation}\label{eq:Delta}
\Simp(b)=\Big\{s\in\Rd:\ s_i\ge0\ (1\le i\le d),\ \langle b,s\rangle\le1\Big\}
\end{equation}
be the \emph{corner simplex} of $b$, i.e.\ the $d$--dimensional simplex with vertices
$0,\bfe_1/b_1,\dots,\bfe_d/b_d$, and set
\begin{equation}\label{eq:cj}
c_j\ =\ j!\ \sigma^{2j}(0)\ V_j\big(\Simp(b)\big),\qquad j=0,1,\dots,d .
\end{equation}
\end{definition}

For $\emptyset\ne I\subseteq\{1,\dots,d\}$, put
$b_I=\sum_{i\in I}b_i\bfe_i$ and $\|b_I\|=(\sum_{i\in I}b_i^2)^{1/2}$, and let
\begin{equation}\label{eq:gammaI}
\ang_I(b)=\frac{\Hm^{\,d-|I|}\big(C_I(b)\cap\Sph\big)}{(d-|I|+1)\,\omega_{d-|I|+1}},
\qquad C_I(b)=\mathrm{cone}\Big(\frac b{\|b\|},\ \{-\bfe_k\}_{k\notin I}\Big),
\end{equation}
be the normalised solid angle of the simplicial cone $C_I(b)$, which has dimension $d-|I|+1$ and lies in
the orthogonal complement of the direction space of the face $\mathrm{conv}\{\bfe_i/b_i:i\in I\}$ of
$\Simp(b)$. By \eqref{eq:angleGauss}, $\ang_I(b)=\P(\zeta\ge0)$ for $\zeta\sim N(0,M_I^{-1})$, where
$$
M_I=\begin{pmatrix} 1 & -\|b\|^{-1}b_{I^c}^\top\\[2pt] -\|b\|^{-1}b_{I^c} & \Id_{\,d-|I|}\end{pmatrix}
$$
is the Gram matrix of the generators of $C_I(b)$ and $b_{I^c}$ is understood as a vector in
$\R^{d-|I|}$. Here $\det M_I=\|b_I\|^2/\|b\|^2>0$ precisely because $I\ne\emptyset$. The following lemma
makes the constants $c_j$ of \eqref{eq:cj} explicit; its proof is given in Section~\ref{ss:cj}.

\begin{lemma}\label{lem:cj}
For $j=0,1,\dots,d$,
\begin{equation}\label{eq:cjexpl}
c_j=\sigma^{2j}(0)\left[\ 2^{\,j-d}\sum_{|I|=j}\ \prod_{i\in I}\frac1{b_i}\ +\
\sum_{|I|=j+1}\ang_I(b)\,\|b_I\|\prod_{i\in I}\frac1{b_i}\right],
\end{equation}
both sums being over the subsets $I$ of $\{1,\dots,d\}$ of the indicated cardinality (the second sum is
empty for $j=d$). In particular
$$
c_0=1,\qquad c_d=\frac{\sigma^{2d}(0)}{\prod_{i=1}^db_i}
=\frac{(-1)^d\sigma^{3d}(0)}{\prod_{i=1}^d\sigma_i'(0)},
$$
$$
c_{d-1}=\frac{\sigma^{2d-2}(0)\big(\|b\|+\sum_{i=1}^db_i\big)}{2\prod_{i=1}^db_i}
=\frac{(-1)^d\sigma^{3d-3}(0)\big(\|\nabla\sigma(0)\|-\sum_{i=1}^d\sigma_i'(0)\big)}
{2\prod_{i=1}^d\sigma_i'(0)} ,
$$
and
$$
c_1=\sigma^{2}(0)\left[2^{1-d}\sum_{i=1}^d\frac1{b_i}
+\sum_{1\le i<k\le d}\ang_{\{i,k\}}(b)\,\frac{\sqrt{b_i^2+b_k^2}}{b_ib_k}\right].
$$
\end{lemma}

\begin{theorem}\label{thm:main}
Assume that
\begin{itemize}
\item[(a)] $X$ has a.s.\ $\mathcal{C}^2$ paths on an open neighbourhood of $F$,
\item[(b)] $Z(t)=(X(t),\nabla X(t))^\top$ is nondegenerate for every $t\in F$,
\item[(c)] $\sigma$ attains its unique global maximum over $F$ at $0$, and
$\sigma_i'(0)<0$ for $i=1,\dots,d$.
\end{itemize}
Then for each fixed $u>0$ the variables $V_j(A_u)$ are integrable for $j=0,1,\dots,d$, and
\begin{equation}\label{eq:main}
\E V_j(A_u)=\frac{c_j}{u^{2j}}\,\bar\Phi\!\left(\frac u{\sigma(0)}\right)
\big[1+O(u^{-2})\big],\qquad u\to\infty,
\end{equation}
with $c_j$ given by \eqref{eq:cj} and \eqref{eq:cjexpl}.
\end{theorem}

The relative error $O(u^{-2})$ in \eqref{eq:main} cannot be improved in general: the volume and
boundary area examples in Section~\ref{sect:open} have nonzero corrections at relative order $u^{-2}$,
cf.\ also Remark~\ref{rem:j0sharp} below. For $j\le d-2$, the curvature of the level surface can
contribute at this order, see \eqref{eq:Ras} and the example in dimension three in
Section~\ref{sect:num}. The following result specifies the quantities on which the error bound depends.

\begin{theorem}\label{thm:quant}
Let the assumptions of Theorem~\ref{thm:main} hold and fix $\varepsilon\in(0,\min_ia_i)$ so small that
$\sigma\in\mathcal{C}^2$ on $Q_\varepsilon=[0,\varepsilon]^d$ and $\nabla\sigma<0$ componentwise on
$Q_\varepsilon$. Then for every $j=0,1,\dots,d$ there are $K_j<\infty$ and $u_j<\infty$ with
\begin{equation}\label{eq:quant}
\left|\ \frac{u^{2j}}{\bar\Phi\big(u/\sigma(0)\big)}\ \E V_j(A_u)\ -\ c_j\ \right|
\ \le\ \frac{K_j}{u^{2}},\qquad u\ge u_j .
\end{equation}
The constants $K_j$ and $u_j$ depend only on the following quantities.
\begin{itemize}
\item the dimension $d$, the order $j$, the side lengths $a_1,\dots,a_d$ of $F$ and the number
$\varepsilon$;
\item the numbers $\sigma(0)$, $\sigma_-=\min_F\sigma$, the vector $b$ of \eqref{eq:b},
$\sup_{Q_\varepsilon}\|\sigma''\|$ and $\min_i\inf_{Q_\varepsilon}(-\sigma_i')$;
\item the variance gap $\sigma(0)-\sup_{F\setminus Q_\varepsilon}\sigma>0$;
\item $\sup_F\|\nabla\sigma\|$;
\item $\sup_F\|C\|$ and $\inf_F\det C$, where $C=\Lambda-\nabla\sigma\nabla\sigma^\top$ is the conditional
covariance matrix \eqref{eq:betaC} of $\nabla X$ given $X$;
\item the bounds $A_q,B_q$ of Lemma~\ref{lem:posmom} for the finitely many orders used in
the curvature estimate in Section~\ref{ss:mainproof}.
\end{itemize}
\end{theorem}

\begin{corollary}[Euler characteristic]\label{cor:j0}
Under the assumptions of Theorem~\ref{thm:main},
$$
\E V_0(A_u)=\bar\Phi\Big(\frac u{\sigma(0)}\Big)\cdot\big[1+O(u^{-2})\big],\qquad u\to+\infty .
$$
\end{corollary}

\begin{remark}\label{rem:j0sharp}
Under the hypotheses of \cite[Theorems~3.1, 3.3 and~8.3]{dC24}, which include additional regularity and nondegeneracy conditions,
both $\P(\sup_{t\in F}X(t)\ge u)$ and $\E V_0(A_u)$ differ from $\bar\Phi(u/\sigma(0))$ only by
$o(\exp\{-u^2/(2\sigma^2(0))-\alpha u^2\})$ for some $\alpha>0$. In that case the relative error
$O(u^{-2})$ of Corollary~\ref{cor:j0} is not sharp. The method of the present paper yields the rate
$O(u^{-2})$ for all $j$ simultaneously, and Section~\ref{sect:open} shows that this rate is attained
for the volume and for the boundary area.
\end{remark}

\begin{corollary}[Volume]\label{cor:jd}
Under the assumptions of Theorem~\ref{thm:main},
$$
\E V_d(A_u)=\E\,\Hm^d(A_u)=\frac{(-1)^d\sigma^{3d}(0)}{u^{2d}\prod_{i=1}^d\sigma_i'(0)}\,
\bar\Phi\Big(\frac u{\sigma(0)}\Big)\big[1+O(u^{-2})\big],\quad u\to+\infty .
$$
\end{corollary}

\begin{corollary}[Boundary area]\label{cor:jd1}
Under the assumptions of Theorem~\ref{thm:main},
$$
\E V_{d-1}(A_u)=\tfrac12\,\E\,\Hm^{d-1}(\partial A_u)
=\frac{c_{d-1}\,\bar\Phi(u/\sigma(0))}{u^{2d-2}}\,\big[1+O(u^{-2})\big],
\quad u\to\infty,
$$
where
$$
c_{d-1}=\frac{(-1)^d}{2}\cdot
\frac{\sigma^{3d-3}(0)\Big(\|\nabla\sigma(0)\|-\sum_{i=1}^d\sigma_i'(0)\Big)}
{\prod_{i=1}^d\sigma_i'(0)} .
$$
The two summands $\|\nabla\sigma(0)\|$ and $-\sum_i\sigma_i'(0)$ are the contributions of the level
surface $\{X=u\}\cap\Int F$ and of the $d$ facets of $F$ meeting at the origin, respectively.
\end{corollary}

\begin{proposition}[Limit shape]\label{prop:shape}
Let the assumptions of Theorem~\ref{thm:main} hold and put $W_u=u\,(X(0)-u)$.
\begin{itemize}
\item[(i)] Conditionally on $\{X(0)>u\}$, $W_u$ converges in distribution, as $u\to+\infty$, to the
exponential law with mean $\sigma^2(0)$, and for every $q>0$
\begin{equation}\label{eq:momtail}
\E\big[(W_u)_+^{\,q}\big]=\Gamma(q+1)\,\sigma^{2q}(0)\,\bar\Phi\Big(\frac u{\sigma(0)}\Big)\,
\big[1+O(u^{-2})\big].
\end{equation}
\item[(ii)] For every $w>0$, under the common-residual Gaussian regression coupling of the laws
conditioned on $X(0)=u+w/u$ (see Section~\ref{sect:shape}),
\[
u^2 A_u\longrightarrow w\Simp(b),\qquad u\to\infty,
\]
almost surely in the Hausdorff metric.
\end{itemize}
\end{proposition}

\section{Auxiliary results}\label{sect:aux}

\subsection{Laplace's method with a varying integrand}\label{ss:lap}

\begin{lemma}\label{lem:lap}
Let $H=\prod_{i=1}^m[0,a_i]$, $m\ge1$, and let $S$ be continuous on $H$ with its unique
minimum at $0$. Suppose $S$ is of class $\mathcal C^2$ on $Q=[0,\varepsilon]^m$,
$0<\varepsilon<\min_i a_i$, with $\partial_i S\ge\delta>0$ on $Q$. Put
$\theta_i=\partial_i S(0)$, $M=\sup_Q\|S''\|$, $\eta=\inf_{H\setminus Q}(S-S(0))$, which is positive since the closure of $H\setminus Q$ is compact and does not contain $0$,
and
\[
D_\lambda=\frac{e^{-\lambda S(0)}}{\lambda^m\prod_{i=1}^m\theta_i}.
\]
Let $0\le f_\lambda\le C\lambda^p$ on $H$, $\lambda\ge1$, with measurable $f_\lambda$ and
$C,p\ge0$. If for some $f_0\ge0$, $L\ge0$ and $\lambda_0\ge1$
\[
|f_\lambda(t)-f_0|\le L(\|t\|_1+\lambda^{-1}),\qquad t\in Q,\quad\lambda\ge\lambda_0,
\]
then, for $\lambda\ge\lambda_0$,
\begin{align}\label{eq:lapquant}
\left|\int_H f_\lambda(t)e^{-\lambda S(t)}\,dt-f_0D_\lambda\right|
&\le \frac{e^{-\lambda S(0)}}{\lambda^{m+1}\delta^m}
\left[L\left(1+\frac m\delta\right)+\frac{f_0 M m(m+1)}{2\delta^2}\right]\notag\\
&\quad+ C\Hm^m(H)\lambda^p e^{-\lambda(S(0)+\eta)}
+f_0D_\lambda\sum_{i=1}^m e^{-\lambda\theta_i\varepsilon}.
\end{align}
In particular, the left-hand side is $O(\lambda^{-1}D_\lambda)$.
\end{lemma}

\begin{proof}
Set $r(t)=\|t\|_1$. On $Q$, both $S(t)-S(0)$ and $\langle\theta,t\rangle$
are at least $\delta r(t)$, and their difference has absolute value at most
$Mr(t)^2/2$. Hence the mean value theorem for the exponential gives
\[
\big|e^{-\lambda(S(t)-S(0))}-e^{-\lambda\langle\theta,t\rangle}\big|
\le \tfrac12\lambda M r(t)^2 e^{-\lambda\delta r(t)}.
\]
Integration against $e^{-\lambda\delta r(t)}\,dt$ over $\R_+^m$ gives
$(\lambda\delta)^{-m}$ times $1$, $m/(\lambda\delta)$ and $m(m+1)/(\lambda\delta)^2$
for $1$, $r(t)$ and $r(t)^2$, respectively. These moments bound the
amplitude and phase errors on $Q$ by the first term of \eqref{eq:lapquant}. On $H\setminus Q$, we
use the gap $\eta$ and the bound $f_\lambda\le C\lambda^p$, which yields the second term. Finally, the
part of the linear phase integral outside $Q$ is bounded by summing the exponential tails in each
coordinate, which gives the last term and finishes the proof.
\end{proof}

\subsection{The mean volume of an excursion on a face}\label{ss:vol}

\begin{lemma}\label{lem:vol}
Assume that $X$ has a.s.\ continuous sample paths on $F$, and that $\sigma$ is
positive on $F$ and of class $\mathcal C^2$ on a neighbourhood of $0$ in $F$.
Suppose that $\sigma$ satisfies assumption (c) of Theorem~\ref{thm:main}.
Let $I\subseteq\{1,\dots,d\}$ with $|I|=k\ge1$. Then
\begin{equation}\label{eq:vol}
\E\,\Hm^{k}\big(A_u\cap F_I\big)=\frac{\sigma^{2k}(0)}{\prod_{i\in I}b_i}\ u^{-2k}\,
\bar\Phi\Big(\frac u{\sigma(0)}\Big)\,\big[1+O(u^{-2})\big],\qquad u\to+\infty,
\end{equation}
with $b$ as in \eqref{eq:b}. If $J$ is a $k$--dimensional face of $F$ with $0\notin\overline J$, then for
every $N>0$
\begin{equation}\label{eq:volfar}
\E\,\Hm^{k}\big(A_u\cap J\big)=o\big(u^{-N}\bar\Phi(u/\sigma(0))\big),\qquad u\to+\infty .
\end{equation}
\end{lemma}

\begin{proof}
Let $J$ be a $k$--dimensional face of $F$. The a.s.\ continuity of the paths makes
$(t,\omega)\mapsto X(t,\omega)$ jointly measurable, so that by Fubini's theorem
\begin{equation}\label{eq:volFub}
\E\,\Hm^k\big(A_u\cap J\big)=\int_J\P\big(X(t)\ge u\big)\,\Hm^k(dt)
=\int_J\bar\Phi\Big(\frac u{\sigma(t)}\Big)\,\Hm^k(dt).
\end{equation}
If $0\notin\overline J$, then $\varsigma_J:=\max_{\overline J}\sigma<\sigma(0)$ by assumption (c), and
the right-hand side of \eqref{eq:volFub} is at most $\Hm^k(J)\bar\Phi(u/\varsigma_J)$. Since by
\eqref{eq:mills}
\begin{equation}\label{eq:expsmall}
\exp\Big[-\frac{u^2}{2\varsigma^2}\Big]=o\big(u^{-N}\bar\Phi(u/\sigma(0))\big),\qquad u\to+\infty,
\end{equation}
for every $0<\varsigma<\sigma(0)$ and every $N>0$, this gives \eqref{eq:volfar}.

Now let $J=\relint F_I$; then the integral \eqref{eq:volFub} can be taken over $F_I$. By
\eqref{eq:mills}, the integrand equals
\[
\bar\Phi(u/\sigma(t))
=\frac{\sigma(t)}{\sqrt{2\pi}\,u}\,e^{-u^2/(2\sigma^2(t))}
[1+O(u^{-2})]
\]
uniformly in $t$. Apply Lemma~\ref{lem:lap} with $S=1/(2\sigma^2)$, $f_\lambda=\sigma$,
$\lambda=u^2$ and $\theta_i=b_i/\sigma^2(0)$, $i\in I$. Thus, the integral of
$\sigma e^{-u^2 S}$ on $F_I$ equals
$\sigma^{2k+1}(0)(\prod_{i\in I} b_i)^{-1}u^{-2k}e^{-u^2/(2\sigma^2(0))}
[1+O(u^{-2})]$. Finally, \eqref{eq:mills} gives
\begin{equation}\label{eq:PhiExp}
(2\pi)^{-1/2}e^{-u^2/(2\sigma^2(0))}
=\frac{u}{\sigma(0)}\,\bar\Phi(u/\sigma(0))[1+O(u^{-2})].
\end{equation}
This proves \eqref{eq:vol}, and the proof is complete.
\end{proof}

For $k=0$, i.e.\ $I=\emptyset$ and $F_I=\{0\}$, the statement \eqref{eq:vol} remains valid with the empty
product equal to $1$. Indeed, $\Hm^0(A_u\cap\{0\})=\I\{X(0)\ge u\}$ has expectation
$\bar\Phi(u/\sigma(0))$; likewise, \eqref{eq:volfar} holds for every vertex $\{t\}\ne\{0\}$ of $F$.

\subsection{Kac--Rice formulae and conditional moments}\label{ss:KR}

\begin{lemma}\label{lem:KR}
Let $J$ be a face with free set $I$, $k=|I|\ge1$, and let $X$ have a.s.\
$\mathcal C^2$ paths and positive variance on $F$. For a nonnegative Borel function
$\phi:\Rd\times\R^{d\times d}\to[0,\infty]$ and a fixed $u\in\R$,
\begin{multline}\label{eq:KR}
\E\int_{\{X=u\}\cap J}\phi(\nabla X(x),X''(x))\,\Hm^{k-1}(dx)\\
=\int_J\E\big[\phi(\nabla X(t),X''(t))\|\nabla_I X(t)\|\mid X(t)=u\big]
p_{X(t)}(u)\,\Hm^k(dt).
\end{multline}
For a signed weight the formula holds if the right-hand side with $|\phi|$ is finite.
The conditional expectation is taken in the Gaussian regression version.
\end{lemma}

\begin{proof}
We prove the formula locally by regression on a single value of the field.
Armentano, Aza\"is and Le\'on \cite{AAL25} give the unweighted formula in Theorem~2.2
and a formula for lower semicontinuous weights in Theorem~6.1 of
\href{https://arxiv.org/abs/2304.07424v4}{arXiv:2304.07424v4}. We give a direct argument since the weight
$\phi$ is merely Borel and no nondegeneracy of the derivative fields is assumed. For $s\in J$, put
$Z_s=X(s)$ and write $X(t)=a(t)Z_s+Y(t)$, where $a(t)=\cov(X(t),Z_s)/\sigma^2(s)$ and $Y$ is
independent of $Z_s$. The coefficient $a$ is of class $\mathcal C^2$ by dominated
differentiation as in Lemma~\ref{lem:sigmaC1}. Since $a(s)=1$, there is a relatively
open neighbourhood of $s$ in $J$ on which $a>0$. On this neighbourhood, fix the path
of $Y$ and put $q(t)=(u-Y(t))/a(t)$. Then the level equation reads $Z_s=q(t)$, and
\[
\|\nabla_I q(t)\|=a(t)^{-1}\|\nabla_I Y(t)+q(t)\nabla_I a(t)\|.
\]
Let us first settle the measurability questions. On a compact subpatch $K$, the fibre $K\cap\{q=z\}$
is measurable as a compact-set-valued map of the residual path and of $z$. Indeed, containment
in an open set is equivalent to the minimum of $|q-z|$ on the compact
complement in $K$ being positive, and the minimum can be taken over a
countable dense set. Hausdorff measures of the compact fibres are measurable
by countable open covers. The coarea formula \cite[Sect.~3.2]{hF69} gives finite fibre mass for
almost every $z$ and each residual path. On these pairs the fibre measures form a Borel kernel,
by compact exhaustion of relatively open sets and a monotone class argument.
Using the zero measure on the exceptional pairs leaves the scalar integral unchanged, and the
derivative evaluations are measurable on this kernel. For the measurability of level-set integrals
of this type see also \cite[Chapt.~6]{AW09}.

Now integrate the level-set integral first in $Z_s$ with density $p_{Z_s}$ and use
the coarea formula for $q$:
\[
\int_{\R}p_{Z_s}(z)\int_{K\cap\{q=z\}}\psi\,d\Hm^{k-1}\,dz
=\int_K\psi(t)\,\|\nabla_Iq(t)\|\,p_{Z_s}(q(t))\,\Hm^k(dt),
\]
where $\psi(t)$ denotes the weight evaluated at the derivatives of $Y+aZ_s$ with $Z_s=q(t)$. The result
is the integral in $t$ of this weight times $\|\nabla_I q(t)\|p_{Z_s}(q(t))$, and the argument applies
on every Borel subset of the neighbourhood. Averaging over $Y$ yields the right-hand integrand in
\eqref{eq:KR}. Indeed, the change of variable $z\mapsto a(t)z+Y(t)$ gives the conditional
density $p_{Z_s}(q(t))/a(t)$ at $u$. For fixed $t$, we first identify the density-weighted law of the
derivative vector by means of bounded continuous test functions. The conditional density
$p_{Z_s}(q(t))/a(t)$ is bounded uniformly in $u$ because $a(t)>0$ and $Z_s$
is Gaussian. Dominated convergence on the residual representation and
Gaussian regression on $X(t)$ give the continuity of both tested expressions in $u$.
The scalar change of variable gives equality for almost every $u$, and continuity
gives equality for every $u$. The resulting equality of finite measures permits the
Borel test function $\phi(g,H)\|\Pi_Ig\|$. In the signed case, apply the formula to the
positive and negative parts of $\phi$. Finally, partition $J$ into disjoint Borel pieces subordinate
to a countable cover by the regression neighbourhoods and sum by Tonelli's theorem, which completes
the proof.
\end{proof}

\begin{lemma}\label{lem:condlaw}
Assume that $X$ has a.s.\ $\mathcal C^1$ paths on $F$, let $t\in F$ with $\sigma(t)>0$, and let $u\in\R$. Then, conditionally on $\{X(t)=u\}$,
\begin{equation}\label{eq:condgrad}
\nabla X(t)\ \sim\ N\big(-u\,\beta(t),\,C(t)\big),
\end{equation}
where
\begin{equation}\label{eq:betaC}
\beta(t)=-\frac{\nabla\sigma(t)}{\sigma(t)},\qquad
C(t)=\Lambda(t)-\nabla\sigma(t)\nabla\sigma(t)^\top .
\end{equation}
Under the assumptions of Definition~\ref{def:simplex}, $\beta(0)=b$. Moreover, $\det\Sigma(t)=\sigma^2(t)\det C(t)$, so that $C(t)$ is positive definite if
and only if $Z(t)$ is nondegenerate. If $\sigma>0$ on $F$, then $\beta$
and $C$ are continuous on $F$.
\end{lemma}

\begin{proof}
By Lemma~\ref{lem:sigmaC1}, $\cov(X(t),\nabla X(t))=\sigma(t)\nabla\sigma(t)$. Hence the Gaussian
regression formulae give the conditional mean $\frac u{\sigma^2(t)}\sigma(t)\nabla\sigma(t)=-u\beta(t)$
and the conditional covariance
$\Lambda(t)-\sigma^{-2}(t)\sigma^2(t)\nabla\sigma(t)\nabla\sigma(t)^\top=C(t)$.
Since $C(t)$ is the conditional covariance matrix of $\nabla X(t)$ given $X(t)$, the block determinant
formula yields $\det\Sigma(t)=\sigma^2(t)\det C(t)$. The continuity of $\Lambda$ follows, exactly as in
Lemma~\ref{lem:sigmaC1}, from the a.s.\ continuity of $\nabla X$ and the Borell--TIS inequality
\cite{Bo75,TIS76}, \cite[Theorem~2.1.1]{AT07}; that of $\nabla\sigma$ is part of
Lemma~\ref{lem:sigmaC1}. The identity at the origin follows from Definition~\ref{def:simplex}.
\end{proof}

\begin{lemma}\label{lem:negmom}
Assume a.s.\ $\mathcal C^1$ paths and $\det\Sigma\ne0$ on $F$, and let $J$ be a face of $F$ with free set $I$, $k=|I|\ge1$. Then for every
$0\le q<k$,
$$
M_q:=\sup_{t\in \overline J}\ \sup_{u\in\R}\ \E\Big(\|\nabla_IX(t)\|^{-q}\ \Big|\ X(t)=u\Big)<\infty .
$$
\end{lemma}

\begin{proof}
By Lemma~\ref{lem:condlaw}, conditionally on $X(t)=u$ the vector $\nabla_IX(t)$ is Gaussian in
$\R^k\cong\mathrm{span}(\bfe_i,i\in I)$ with mean $-u\,\Pi_I\beta(t)$ and covariance
$C_{(I)}(t):=\Pi_IC(t)\Pi_I^\top$, which is positive definite as a principal submatrix of the positive
definite matrix $C(t)$. Since $C$ is continuous and positive definite on the compact set $\overline J$, we
have $\gamma_0:=\inf_{t\in\overline J}\det C_{(I)}(t)>0$, so that the conditional density $p_{t,u}$ of
$\nabla_IX(t)$ satisfies
$$
\sup_{t\in\overline J}\ \sup_{u\in\R}\ \sup_{y\in\R^k}p_{t,u}(y)\ \le\
(2\pi)^{-k/2}\gamma_0^{-1/2}=:M<\infty ,
$$
uniformly in the mean. Hence
\begin{align*}
\E\big(\|\nabla_IX(t)\|^{-q}\,\big|\,X(t)=u\big)
&\le M\int_{\|y\|\le1}\|y\|^{-q}\,dy+\int_{\|y\|>1}\|y\|^{-q}p_{t,u}(y)\,dy\\
&\le \frac{M\,k\,\omega_k}{k-q}+1 ,
\end{align*}
which is the assertion.
\end{proof}

\begin{lemma}\label{lem:posmom}
Assume a.s.\ $\mathcal C^2$ paths on $F$ and $\inf_F\sigma>0$. Then for every $q\ge1$ there are
constants $A_q,B_q>0$ such that
$$
\sup_{t\in F}\ \E\Big(\|X''(t)\|^{q}\ \Big|\ X(t)=u\Big)\le(A_q+B_q|u|)^{q},\qquad u\in\R,
$$
where $\|\cdot\|$ is the operator norm.
\end{lemma}

\begin{proof}
Since $\|X''\|\le d\max_{i,l}|X''_{il}|$, it suffices to bound $\E(|X''_{il}|^q\,|\,X(t)=u)$ for every
$i,l$. Fix $i,l$ and put
$$
\xi=X_{il}''(t)-\frac{\E\big(X_{il}''(t)X(t)\big)}{\sigma^2(t)}\,X(t) .
$$
Then $\E\big(\xi X(t)\big)=0$, so that $\xi$ and $X(t)$ are uncorrelated and, being jointly Gaussian,
independent. Therefore
$$
\E\big(|X_{il}''(t)|^q\,\big|\,X(t)=u\big)=\E\big|\xi+a_u(t)\big|^q,\qquad
a_u(t)=\frac{\E\big(X_{il}''(t)X(t)\big)}{\sigma^2(t)}\,u ,
$$
and, by Minkowski's inequality in $L^q$,
$$
\E|\xi+a_u|^q\le\Big(\big(\E|\xi|^q\big)^{1/q}+|a_u|\Big)^q
=\Big(\beta_q^{1/q}\big(\E\xi^2\big)^{1/2}+|a_u|\Big)^q ,
$$
where $\beta_q$ is the $q$-th absolute moment of the standard normal law. It remains to bound
$\sup_F\E\xi^2$ and the regression coefficient in $a_u$. Since $X\in\mathcal{C}^2(F)$ a.s., the variables
$\sup_F|X|$ and $\sup_F|X''_{il}|$ are a.s.\ finite and have, by \cite[Theorem~2.1.2]{AT07}, moments of
all orders. Exactly as in the proof of Lemma~\ref{lem:sigmaC1}, dominated convergence shows that
$t\mapsto\E X_{il}''(t)^2$, $t\mapsto\E\big(X_{il}''(t)X(t)\big)$ and $t\mapsto\sigma^2(t)$ are continuous
on $F$. As $\sigma\ge\sigma_-:=\inf_F\sigma>0$ by hypothesis and $F$ is compact, both
$$
\sup_{t\in F}\E\xi^2(t)\le\sup_{t\in F}\E[(X_{il}''(t))^2]
\quad\text{and}\quad
\sup_{t\in F}\frac{|\E[X_{il}''(t)X(t)]|}{\sigma^2(t)}
$$
are finite, and the proof is complete.
\end{proof}

\subsection{A second order expansion of the conditional amplitude}\label{ss:expand}

\begin{lemma}\label{lem:expand}
Let $G:\Rd\to\R$ be Borel measurable, with $|G(g)|\le\|g\|$. Suppose that $G$ is of
class $\mathcal C^2$ on a neighbourhood of $\overline B(a,2r)$ for some $r>0$.
Let $\xi$ be standard Gaussian in $\Rd$ and $\|T\|\le\vartheta$, $\vartheta>0$. Then
\begin{equation}\label{eq:expand}
|\E G(a+\epsilon T\xi)-G(a)|
\le \tfrac12\sup_{B(a,2r)}\|G''\|\,\vartheta^2 d\,\epsilon^2
+K e^{-r^2/(8\vartheta^2\epsilon^2)},\qquad 0<\epsilon\le 1,
\end{equation}
where $K$ depends only on $d,\|a\|$ and $\vartheta$. If $G$ is of class $\mathcal C^4$
on that neighbourhood, then
\begin{equation}\label{eq:expand2}
\E G(a+\epsilon T\xi)=G(a)+\tfrac12\epsilon^2
\tr(TT^\top G''(a))+O(\epsilon^4).
\end{equation}
\end{lemma}

\begin{proof}
Use Taylor's formula on the event $\{\|\xi\|\le r/(\vartheta\epsilon)\}$. This event is symmetric,
so that the first-order term integrates to zero, and the quadratic bound in
\eqref{eq:expand} follows from $\E\|\xi\|^2=d$. On the complement, the difference is
bounded by $2\|a\|+\vartheta\|\xi\|$ since $\epsilon\le1$. Multiplying by
$e^{\|\xi\|^2/8}e^{-r^2/(8\vartheta^2\epsilon^2)}$ gives the stated bound, since the
Gaussian exponential moment with the linear weight is finite. For
\eqref{eq:expand2}, expand to order three with a fourth-order remainder on the
same event. The cubic term vanishes by symmetry, and replacing the truncated
second moment by the full one changes the estimate by an exponentially small
amount. The estimates are uniform as long as the displayed derivative norms,
$\|a\|$, $\vartheta$ and $1/r$ are bounded.
\end{proof}

\section{Proof of Theorem~\ref{thm:main} and of its corollaries}\label{sect:proofs}

Throughout this section, we assume the hypotheses of Theorem~\ref{thm:main}.
By Remark~\ref{rem:sigmapos}, $\sigma\ge\sigma_->0$ on $F$. Put
$$
\Psi(u)=\bar\Phi\Big(\frac u{\sigma(0)}\Big),
$$
and note that relations \eqref{eq:PhiExp} and \eqref{eq:expsmall} will be used repeatedly.

The case $j=d$ is Lemma~\ref{lem:vol} with $I=\{1,\dots,d\}$, together with $V_d=\Hm^d$ and
$$
\frac{\sigma^{2d}(0)}{\prod_ib_i}=\frac{(-1)^d\sigma^{3d}(0)}{\prod_i\sigma_i'(0)} ,
$$
which proves Corollary~\ref{cor:jd}. In the sequel, we assume $0\le j\le d-1$.

\subsection{The stratification of \texorpdfstring{$A_u$}{Au}}\label{ss:strat}

\begin{lemma}\label{lem:admiss}
Let $u>0$. Almost surely, $A_u$ is of positive reach if nonempty. The strata of
$\partial A_u$ are exactly the nonempty sets
$$
S^{\rm f}_J=\{X>u\}\cap J\ \ (\dim J\le d-1),\qquad S^{\rm c}_J=\{X=u\}\cap J,
$$
of dimensions $\dim S^{\rm f}_J=\dim J$ and $\dim S^{\rm c}_J=\dim J-1$,
where the curved strata occur only for $\dim J\ge1$. The normal cones are
\begin{align}
N(x,A_u)&=\mathrm{cone}\big(\{\nu_k(J)\}_{k\notin I}\big), && x\in S^{\rm f}_J,\label{eq:Nflat}\\
N(x,A_u)&=\mathrm{cone}\Big(\{\nu_k(J)\}_{k\notin I},\ -\tfrac{\nabla X(x)}{\|\nabla X(x)\|}\Big),
&& x\in S^{\rm c}_J.\label{eq:Ncurv}
\end{align}
In particular, almost surely $\nabla_IX\ne0$ on $\{X=u\}\cap\overline J$ for every face
$J$ with free set $I\ne\emptyset$; whenever $\{X=u\}$ meets a face of $F$, the intersection is transversal.
\end{lemma}

\begin{proof}
Fix $u$ and a face $J$ of dimension $k\ge1$. By compactness and assumption (b),
the density of $(X(t),\nabla_I X(t))$ is bounded uniformly in $t\in\overline J$.
A mesh of size $n^{-1}$ in $\overline J$ has $O(n^k)$ points. On the event that
the $\mathcal{C}^1$ norm of $(X,\nabla_I X)$ is at most a fixed $M$, a zero of
$(X-u,\nabla_I X)$ forces its norm at some mesh point to be at most $cM/n$ with $c=\sqrt k$.
By the union bound over the mesh points and the density bound, the event that some mesh point
has $\|(X-u,\nabla_IX)\|\le cM/n$ has probability $O(n^k(M/n)^{k+1})=O(M^{k+1}/n)$.
Let first $n\to\infty$ and then $M\to\infty$, using the a.s.\ finiteness of the
$\mathcal{C}^1$ norm. At each vertex, the event $X=u$ has probability zero.
Taking the intersection over the finitely many faces, one gets transversality on all faces.

On this event of probability one, fix a face $J=J(I,\varepsilon)$ and
$x\in\partial A_u\cap J$. In a small neighbourhood $U$ of $x$ we have
$$
A_u\cap U=\big\{t\in U:\ g_0(t)\ge0,\ g_k(t)\ge0\ (k\notin I)\big\},
$$
$$
g_0=X-u,\qquad g_k(t)=\begin{cases}t_k,&\varepsilon_k=0,\\ a_k-t_k,&\varepsilon_k=1.\end{cases}
$$
Thus $g_k\ge0$ on $F$, $\nabla g_k=-\nu_k$, and $g_k(x)=0$ exactly for the facets of $F$ through $x$. The
gradients $\nabla g_k=\mp\bfe_k$, $k\notin I$, are orthonormal, and $\nabla g_0=\nabla X$ is linearly
independent of them if and only if $\Pi_{I}\nabla X(x)=\nabla_{I}X(x)\ne0$. If $g_0(x)=0$, the tangential
gradient is nonzero by transversality; if $g_0(x)>0$, only the facet constraints are active. Thus, the
active gradients are linearly independent at every point of $\partial A_u$, and Section~\ref{ss:Mink}
yields the positive reach of $A_u$ as well as the normal cone generated by the vectors $-\nabla g_i(x)$
for the active indices $i$. This gives \eqref{eq:Nflat} and \eqref{eq:Ncurv}. Finally, the sets with a
fixed list of active constraints are exactly the stated strata, and the proof is complete.
\end{proof}

\begin{lemma}\label{lem:decomp}
Let $0\le j\le d-1$ and $u>0$. Almost surely,
\begin{equation}\label{eq:decomp}
V_j(A_u)=T_1(u)+T_2(u)+R(u),
\end{equation}
where the sums below run over the faces $J$ of $F$ of the indicated dimension and
\begin{align}
T_1(u)&=2^{\,j-d}\sum_{\dim J=j}\Hm^j\big(A_u\cap J\big),\label{eq:T1}\\
T_2(u)&=\sum_{\dim J=j+1}\ \int_{\{X=u\}\cap J}h_J\big(\nabla X(x)\big)\,\Hm^j(dx),\label{eq:T2}\\
R(u)&=\frac1{(d-j)\omega_{d-j}}\sum_{\dim J\ge j+2}\ \int_{\{X=u\}\cap J}\!\!\!
\Theta_J\big(\nabla X\big)\, e_{\dim J-1-j}(\kappa)\, d\Hm^{\dim J-1}. \label{eq:R}
\end{align}
Here, for a face $J=J(I,\varepsilon)$ and $g\in\Rd$ with $\Pi_Ig\ne0$,
\begin{equation}\label{eq:hJ}
h_J(g)=\frac{\Hm^{\,d-j-1}\big(C_J(g)\cap\Sph\big)}{(d-j)\,\omega_{d-j}},\qquad
C_J(g)=\mathrm{cone}\Big(\{\nu_k(J)\}_{k\notin I},\ -\frac g{\|g\|}\Big).
\end{equation}
The function $h_J$ is used for $\dim J=j+1$ and satisfies $0\le h_J\le1$.
For $\dim J\ge j+1$, put
$$
\Theta_J(g)=\int_{C_J(g)\cap\Sph}\big\langle\nu,\hat n(g)\big\rangle^{\dim J-1-j}\,
\Hm^{\,d-\dim J}(d\nu),\qquad \hat n(g)=-\frac{\Pi_Ig}{\|\Pi_Ig\|}.
$$
Then $0\le\Theta_J\le(d-\dim J+1)\omega_{d-\dim J+1}$, since every generator
of $C_J(g)$ has nonnegative scalar product with $\hat n(g)$. By Lemma~\ref{lem:admiss}, $\|\nabla_IX\|$ is
bounded away from zero on the compact set $\{X=u\}\cap\overline J$, so that all integrals in \eqref{eq:T2}
and \eqref{eq:R} are a.s.\ finite. Here
$\kappa(x)=(\kappa_1(x),\dots,\kappa_{\dim J-1}(x))$ are the principal curvatures of the hypersurface
$\{X=u\}\cap J$ of $J$ with respect to $\hat n(\nabla X(x))$, i.e.\ the eigenvalues of the shape operator
\begin{equation}\label{eq:shape}
\mathcal{S}(x)=-\frac{P(x)\,X_I''(x)\,P(x)}{\|\nabla_IX(x)\|}\bigg|_{T_x},
\end{equation}
$P(x)$ being the orthogonal projection onto the tangent space
$T_x=\{v\in\mathrm{span}(\bfe_i,i\in I):\langle v,\nabla_IX(x)\rangle=0\}$. In particular
\begin{equation}\label{eq:kapbd}
\big|e_l(\kappa(x))\big|\le\binom{\dim J-1}{l}\left(\frac{\|X''(x)\|}{\|\nabla_IX(x)\|}\right)^{l} .
\end{equation}
\end{lemma}

\begin{proof}
We apply \eqref{eq:stratSteiner} to $A=A_u$, which is possible by Lemma~\ref{lem:admiss}, and treat the
flat and the curved strata separately.

\emph{Flat strata.} If $S=S^{\rm f}_J=\{X>u\}\cap J$, then $S$ is an open subset of the affine hull of $J$,
whence $\kappa^S\equiv0$ and $e_{\dim S-j}(\kappa^S)=0$ unless $\dim S=\dim J=j$, in which case
$e_0=1$. By \eqref{eq:Nflat}, the normal cone is the constant simplicial cone generated by the $d-j$
orthonormal vectors $\{\nu_k(J)\}_{k\notin I}$, i.e.\ an orthant of $\mathrm{span}(\bfe_k,\,k\notin I)$,
so that
$$
\Hm^{\,d-1-j}\big(N(x,A_u)\cap\Sph\big)=2^{-(d-j)}(d-j)\,\omega_{d-j}
$$
and the contribution of $S^{\rm f}_J$ to $V_j(A_u)$ equals
$2^{\,j-d}\Hm^j(\{X>u\}\cap J)$. If $j\ge1$, Lemma~\ref{lem:admiss} gives
$\Hm^j(\{X=u\}\cap J)=0$, because the intersection has dimension $j-1$;
if $j=0$, the same conclusion follows from $\P(X(v)=u)=0$ at the vertex
$v$ of $J$. Thus, that contribution equals $2^{\,j-d}\Hm^j(A_u\cap J)$, and
summing over the $j$--dimensional faces gives \eqref{eq:T1}.

\emph{Curved strata.} Let $S=S^{\rm c}_J=\{X=u\}\cap J$ and
$m:=\dim S=\dim J-1$. If $m<j$, the stratum contributes zero by
\eqref{eq:stratSteiner}. Suppose now that $m\ge j$. In the affine hull of $J$, the
outer unit normal of $A_u\cap J=\{X|_J\ge u\}$ on $S$ is
$\hat n=-\nabla_IX/\|\nabla_IX\|$, and the tangential derivative of $\hat n$
gives \eqref{eq:shape}. The normal space in $\Rd$ is spanned by $\hat n$
and the vectors $\bfe_k$, $k\notin I$. The second fundamental form in each
of the latter directions vanishes, because $S$ lies in the affine hull of $J$.
Hence, by Section~\ref{ss:Mink}, $\kappa^S_i(x,\nu)=\langle\nu,\hat n(x)\rangle\,\kappa_i(x)$, and
the homogeneity of $e_l$ yields
$$
e_{m-j}\big(\kappa^S(x,\nu)\big)=\big\langle\nu,\hat n(x)\big\rangle^{\,m-j}\,e_{m-j}\big(\kappa(x)\big) .
$$
Using $\Hm^{d-1-m}=\Hm^{d-\dim J}$, one gets that the contribution of $S^{\rm c}_J$ to $V_j(A_u)$ equals
$$
\frac1{(d-j)\omega_{d-j}}\int_{S}\Theta_J\big(\nabla X(x)\big)\,e_{m-j}\big(\kappa(x)\big)\,\Hm^{m}(dx).
$$
For $m=j$ we have $e_0=1$ and
$\Theta_J=\Hm^{d-j-1}(N(x,A_u)\cap\Sph)$, which gives the $J$--summand of \eqref{eq:T2}; for
$m\ge j+1$ the integral is the $J$--summand of \eqref{eq:R}.

Finally, $\|\mathcal{S}\|\le\|X_I''\|/\|\nabla_IX\|\le\|X''\|/\|\nabla_IX\|$ and
$|e_l(\kappa)|\le\binom ml\max_i|\kappa_i|^l$ give \eqref{eq:kapbd}, whereas
$\Theta_J\le\Hm^{d-\dim J}(\mathbb{S}^{d-\dim J})=(d-\dim J+1)\omega_{d-\dim J+1}$ follows from
$|\langle\nu,\hat n\rangle|\le1$. This completes the proof.
\end{proof}

\begin{remark}\label{rem:hcont}
By \eqref{eq:angleGauss}, the function $h_J$ of \eqref{eq:hJ} is a Gaussian orthant probability,
namely $h_J(g)=\P\{\zeta\ge0\}$ with $\zeta\sim N(0,M_J(g)^{-1})$, where $M_J(g)$ is the Gram matrix of
the $d-j$ unit vectors generating $C_J(g)$. The entries of $M_J(g)$ are smooth functions of $g/\|g\|$,
and $M_J(g)\succ0$ exactly when $\Pi_Ig\ne0$. Consequently, $h_J$ is continuous on $\{g:\Pi_Ig\ne0\}$,
satisfies $0\le h_J\le1$, and is homogeneous of degree $0$ under positive scalings. Moreover, on
compact subsets of $\{g:\Pi_I g\ne0\}$ the eigenvalues of $M_J(g)$ are uniformly bounded away from
zero, and a polynomial times a decaying Gaussian bounds the density and its parameter derivatives.
We may therefore differentiate the orthant integral, so that $h_J$ is smooth there. In the sequel, we
extend $h_J$ by zero where $\Pi_I g=0$. For $J=\relint F_I$ one has $\nu_k=-\bfe_k$, and a comparison
of \eqref{eq:hJ} and \eqref{eq:gammaI} gives
\begin{equation}\label{eq:hgamma}
h_{\relint F_I}(-b)=\ang_I(b),\qquad |I|=j+1 .
\end{equation}
\end{remark}

\subsection{Proof of Lemma~\ref{lem:cj}}\label{ss:cj}

The simplex $\Simp(b)$ of \eqref{eq:Delta} has the $d+1$ vertices $v_0=0$ and $v_i=\bfe_i/b_i$,
$i=1,\dots,d$, and its facets are
$$
H_0=\Simp(b)\cap\{\langle b,s\rangle=1\},\qquad H_k=\Simp(b)\cap\{s_k=0\},\quad k=1,\dots,d,
$$
with outer unit normals $b/\|b\|$ and $-\bfe_k$, respectively. Its $j$--dimensional faces are the convex
hulls of the $(j+1)$--element subsets of $\{v_0,\dots,v_d\}$ and thus split into the two families
$$
G^{\rm a}_I=\mathrm{conv}\big(\{0\}\cup\{v_i\}_{i\in I}\big)\ \ (|I|=j),\qquad
G^{\rm b}_I=\mathrm{conv}\big(\{v_i\}_{i\in I}\big)\ \ (|I|=j+1).
$$
We compute the volumes and the external angles of these faces separately.

\emph{Volumes.} The face $G^{\rm a}_I$ is a right simplex with mutually orthogonal legs of lengths
$b_i^{-1}$, $i\in I$, so that
\begin{equation}\label{eq:volGa}
\Hm^j\big(G^{\rm a}_I\big)=\frac1{j!}\prod_{i\in I}\frac1{b_i} .
\end{equation}
For $G^{\rm b}_I$ with $|I|=j+1$, pick $i_0\in I$. Inside $\mathrm{span}(\bfe_i,i\in I)$, the orthogonal
projection onto $\{s_{i_0}=0\}$ maps $G^{\rm b}_I$ bijectively onto $G^{\rm a}_{I\setminus\{i_0\}}$ and
multiplies the $j$--dimensional volume by $\big|\langle b_I/\|b_I\|,\bfe_{i_0}\rangle\big|=b_{i_0}/\|b_I\|$,
because $b_I/\|b_I\|$ is the unit normal of the affine hull of $G^{\rm b}_I$ within
$\mathrm{span}(\bfe_i,i\in I)$. Hence, by \eqref{eq:volGa},
\begin{equation}\label{eq:volGb}
\Hm^j\big(G^{\rm b}_I\big)=\frac{\|b_I\|}{b_{i_0}}\cdot\frac1{j!}\prod_{i\in I\setminus\{i_0\}}\frac1{b_i}
=\frac{\|b_I\|}{j!}\prod_{i\in I}\frac1{b_i} .
\end{equation}

\emph{External angles.} All the vertices of $G^{\rm a}_I$ lie in $H_k$ for every $k\notin I$, and
$0=v_0\notin H_0$; hence the facets of $\Simp(b)$ containing $G^{\rm a}_I$ are exactly $H_k$, $k\notin I$,
so that
$$
N\big(G^{\rm a}_I,\Simp(b)\big)=\mathrm{cone}\big(\{-\bfe_k\}_{k\notin I}\big)
$$
is an orthant of the $(d-j)$--dimensional space $\mathrm{span}(\bfe_k,\,k\notin I)$, whence
\begin{equation}\label{eq:angGa}
\ang\big(G^{\rm a}_I,\Simp(b)\big)=2^{-(d-j)} .
\end{equation}
Analogously, all vertices of $G^{\rm b}_I$ lie in $H_0$ and in $H_k$ for $k\notin I$, so that
$$
N\big(G^{\rm b}_I,\Simp(b)\big)=\mathrm{cone}\Big(\frac b{\|b\|},\ \{-\bfe_k\}_{k\notin I}\Big)=C_I(b)
$$
is a simplicial cone of dimension $1+(d-j-1)=d-j$, and by \eqref{eq:gammaI}
\begin{equation}\label{eq:angGb}
\ang\big(G^{\rm b}_I,\Simp(b)\big)=\ang_I(b).
\end{equation}

Substituting \eqref{eq:volGa}--\eqref{eq:angGb} into the external angle formula \eqref{eq:extangle}
yields
$$
V_j\big(\Simp(b)\big)=\frac1{j!}\left[2^{\,j-d}\sum_{|I|=j}\prod_{i\in I}\frac1{b_i}
+\sum_{|I|=j+1}\ang_I(b)\,\|b_I\|\prod_{i\in I}\frac1{b_i}\right],
$$
which together with \eqref{eq:cj} is exactly \eqref{eq:cjexpl}.

The special cases follow at once. For $j=d$, only $I=\{1,\dots,d\}$ occurs in the first sum and the
second sum is empty, so that $c_d=\sigma^{2d}(0)/\prod_ib_i$; by \eqref{eq:b}, this equals
$(-1)^d\sigma^{3d}(0)/\prod_i\sigma_i'(0)$. For $j=d-1$, the cone $C_{\{1,\dots,d\}}(b)$ is the ray
$\R_+b$ in a one--dimensional space, so that
$\ang_{\{1,\dots,d\}}(b)=\Hm^0(\{b/\|b\|\})/(1\cdot\omega_1)=\frac12$; since
$\sum_{|I|=d-1}\prod_{i\in I}b_i^{-1}=\big(\prod_ib_i\big)^{-1}\sum_ib_i$, we obtain
$c_{d-1}=\sigma^{2d-2}(0)\big(\sum_ib_i+\|b\|\big)/\big(2\prod_ib_i\big)$, which by \eqref{eq:b} is the
constant of Corollary~\ref{cor:jd1}. For $j=0$, the formula gives
$V_0(\Simp(b))=2^{-d}+\sum_{i=1}^d\ang_{\{i\}}(b)$, and since the normal cones at the vertices of a
polytope tile $\Rd$, this equals $1$. Thus $c_0=1$ and, as a by--product,
\begin{equation}\label{eq:angident}
\sum_{i=1}^d\ang_{\{i\}}(b)=1-2^{-d} .
\end{equation}
Lemma~\ref{lem:cj} is proved.
\qed

\subsection{Proof of Theorem~\ref{thm:main}}\label{ss:mainproof}

Let $0\le j\le d-1$. We use the decomposition \eqref{eq:decomp} and treat its three terms separately
in Steps 1--3 below; Step 4 assembles the result.

\medskip\noindent
\textbf{Step 1: the term $T_1$.} By Lemma~\ref{lem:vol} and the remark following it, for every
$j$--dimensional face $J$ of $F$ with $0\notin\overline J$ we have
$\E\Hm^j(A_u\cap J)=o(u^{-N}\Psi(u))$ for every $N>0$, whereas for $J=\relint F_I$ with $|I|=j$,
$$
\E\,\Hm^j\big(A_u\cap \relint F_I\big)=\frac{\sigma^{2j}(0)}{\prod_{i\in I}b_i}\ u^{-2j}\,
\Psi(u)\,\big[1+O(u^{-2})\big] .
$$
Summing over the $\binom dj$ sets $I$ with $|I|=j$ and using \eqref{eq:T1}, we obtain
\begin{equation}\label{eq:T1as}
\E\,T_1(u)=2^{\,j-d}\,\sigma^{2j}(0)\sum_{|I|=j}\ \prod_{i\in I}\frac1{b_i}\ \cdot\ u^{-2j}\,\Psi(u)\,
\big[1+O(u^{-2})\big] ,
\end{equation}
which is $u^{-2j}\Psi(u)[1+O(u^{-2})]$ times the first summand of \eqref{eq:cjexpl}.

\medskip\noindent
\textbf{Step 2: the term $T_2$.} Let $J=J(I,\varepsilon)$ be a face of dimension $|I|=j+1$. Applying
Lemma~\ref{lem:KR} with $\phi(g,h)=h_J(g)$, which is bounded by $1$ and continuous where $\Pi_Ig\ne0$ by
Remark~\ref{rem:hcont}, we get
\begin{multline}\label{eq:T2KR}
\E\int_{\{X=u\}\cap J}h_J\big(\nabla X(x)\big)\,\Hm^j(dx)\\
=\int_J\E\Big(h_J\big(\nabla X(t)\big)\big\|\nabla_IX(t)\big\|\ \Big|\ X(t)=u\Big)\,
\frac{e^{-u^2/(2\sigma^2(t))}}{\sqrt{2\pi}\,\sigma(t)}\,\Hm^{j+1}(dt).
\end{multline}
By Lemma~\ref{lem:condlaw}, we may realise the conditional law as $\nabla X(t)=-u\beta(t)+C(t)^{1/2}\xi$
with $\xi\sim N(0,\Id_d)$ not depending on $(t,u)$. Since $h_J$ is homogeneous of degree $0$,
\begin{equation}\label{eq:Psidef}
\frac1u\,\E\Big(h_J(\nabla X(t))\|\nabla_IX(t)\|\ \Big|\ X(t)=u\Big)=\Psi_J\Big(t,\frac1u\Big),\qquad u>0,
\end{equation}
where, for $t\in\overline J$ and $\epsilon\in\R$,
$$
\Psi_J(t,\epsilon)=\E\Big[h_J\big(-\beta(t)+\epsilon\,C(t)^{1/2}\xi\big)\cdot
\big\|\Pi_I\beta(t)-\epsilon\,\Pi_IC(t)^{1/2}\xi\big\|\Big].
$$
We distinguish the faces through the origin from the remaining ones.

\emph{Faces through the origin.} Let $J=\relint F_I$ with $|I|=j+1$ and put
$$
G_I(g)=h_J(g)\,\big\|\Pi_Ig\big\|,\qquad g\in\Rd ,
$$
so that $\Psi_J(t,\epsilon)=\E\,G_I\big(-\beta(t)+\epsilon C(t)^{1/2}\xi\big)$.
By Remark~\ref{rem:hcont}, $G_I$ is smooth on $\{g:\Pi_I g\ne0\}$ and
$|G_I(g)|\le\|g\|$. At $-b$ we have
\begin{equation}\label{eq:Psi00}
G_I(-b)=\ang_I(b)\|b_I\|=\Psi_J(0,0).
\end{equation}
Choose a small cube at $0$ in $F$ on which $-\beta(t)$ stays in a compact
ball about $-b$ contained in $\{g:\Pi_I g\ne0\}$. Then Lemma~\ref{lem:expand} yields
$|\Psi_J(t,\epsilon)-G_I(-\beta(t))|\le C\epsilon^2$ for small $|\epsilon|$,
uniformly on this cube. Since the derivative of $\beta$ and the derivative
of $G_I$ on the ball are bounded, we obtain
\begin{equation}\label{eq:Psilim}
|\Psi_J(t,\epsilon)-\ang_I(b)\|b_I\||\le C(\|t\|_1+\epsilon^2).
\end{equation}

By \eqref{eq:T2KR} and \eqref{eq:Psidef},
$$
\E\int_{\{X=u\}\cap \relint F_I}h_J(\nabla X)\,d\Hm^j
=u\int_{F_I}f_\lambda(t)\,e^{-\lambda S(t)}\,\Hm^{j+1}(dt),\qquad \lambda=u^2 ,
$$
with
$$
S(t)=\frac1{2\sigma^2(t)},\qquad
f_\lambda(t)=\frac{\Psi_{\relint F_I}\big(t,\lambda^{-1/2}\big)}{\sqrt{2\pi}\,\sigma(t)} .
$$
Now we check the conditions of Lemma~\ref{lem:lap}. The phase satisfies the conditions of
Lemma~\ref{lem:lap} with $\theta_i=b_i/\sigma^2(0)$. By \eqref{eq:Psilim} and the Lipschitz
continuity of $1/\sigma$ near $0$, the amplitude satisfies the local bound of that lemma, on the smaller
of the cube of \eqref{eq:Psilim} and the cube of Lemma~\ref{lem:lap}, with
$f_0=\ang_I(b)\|b_I\|/(\sqrt{2\pi}\,\sigma(0))$. For $\lambda\ge1$, it is bounded on each face by
\[
\frac{\sup_F\|\beta\|+\sup_F\|C^{1/2}\|\,\E\|\xi\|}{\sqrt{2\pi}\,\sigma_-}.
\]
Consequently, Lemma~\ref{lem:lap} gives
\[
\int_{F_I} f_\lambda(t)e^{-\lambda S(t)}\,\Hm^{j+1}(dt)
=f_0\,\frac{(\sigma(0)/u)^{2(j+1)}}{\prod_{i\in I} b_i}\,
e^{-u^2 S(0)}[1+O(u^{-2})],
\]
whence multiplying by $u$ and using \eqref{eq:PhiExp} one gets
\begin{equation}\label{eq:T2lead}
\E\int_{\{X=u\}\cap\relint F_I}h_J(\nabla X)\,d\Hm^j
=\sigma^{2j}(0)\,\ang_I(b)\,\|b_I\|\prod_{i\in I}\frac1{b_i}\ \frac{\Psi(u)}{u^{2j}}\,
\big[1+O(u^{-2})\big] .
\end{equation}

\emph{Faces not through the origin.} If $0\notin\overline J$ and $\dim J=j+1$, then
$\varsigma_J=\max_{\overline J}\sigma<\sigma(0)$. Bounding $h_J\le1$ in \eqref{eq:T2KR} and using the
above bound on $f_\lambda$, we get
$$
\E\int_{\{X=u\}\cap J}h_J(\nabla X)\,d\Hm^j\le C\,u\,\Hm^{j+1}(J)\,
\exp\Big[-\frac{u^2}{2\varsigma_J^2}\Big]=o\big(u^{-N}\Psi(u)\big)
$$
for every $N>0$ by \eqref{eq:expsmall}. Summing over all faces of dimension $j+1$, we conclude from
\eqref{eq:T2lead} that
\begin{equation}\label{eq:T2as}
\E\,T_2(u)=\sigma^{2j}(0)\sum_{|I|=j+1}\ang_I(b)\,\|b_I\|\prod_{i\in I}\frac1{b_i}\cdot
u^{-2j}\,\Psi(u)\,\big[1+O(u^{-2})\big],
\end{equation}
which is $u^{-2j}\Psi(u)[1+O(u^{-2})]$ times the second summand of \eqref{eq:cjexpl}.

\medskip\noindent
\textbf{Step 3: the remainder $R$.} Let $J=J(I,\varepsilon)$ with $k=|I|=\dim J\ge j+2$ and put
$l=k-1-j\ge1$. By Lemma~\ref{lem:decomp}, \eqref{eq:kapbd} and
$\Theta_J\le(d-k+1)\omega_{d-k+1}$, the $J$--summand $R_J(u)$ of $R(u)$ is bounded in absolute value by
$$
C_{d,j,k}\int_{\{X=u\}\cap J}\left(\frac{\|X''(x)\|}{\|\nabla_IX(x)\|}\right)^{l}\Hm^{k-1}(dx),
$$
so that by Lemma~\ref{lem:KR}
\begin{equation}\label{eq:Rbd}
\E\big|R_J(u)\big|\le C\int_J\E\left(\frac{\|X''(t)\|^{l}}{\|\nabla_IX(t)\|^{\,l-1}}\ \bigg|\ X(t)=u\right)
\frac{e^{-u^2/(2\sigma^2(t))}}{\sqrt{2\pi}\,\sigma(t)}\,\Hm^k(dt).
\end{equation}
If $l=1$, the conditional expectation is at most $A_1+B_1u$ by Lemma~\ref{lem:posmom}. If $l\ge2$, then
$l-1=k-2-j\le k-2<k$, so that we may choose $p>1$ so close to $1$ that $p(l-1)<k$, and put $q=p/(p-1)$;
by H\"older's inequality and Lemmas~\ref{lem:negmom} and \ref{lem:posmom},
\begin{multline}\label{eq:Rholder}
\E\left(\frac{\|X''\|^{l}}{\|\nabla_IX\|^{\,l-1}}\ \bigg|\ X(t)=u\right)\\
\le\Big(\E\big(\|\nabla_IX\|^{-p(l-1)}\,\big|\,X(t)=u\big)\Big)^{1/p}
\Big(\E\big(\|X''\|^{ql}\,\big|\,X(t)=u\big)\Big)^{1/q}\\
\le C\,(1+u)^{l},
\end{multline}
uniformly in $t\in\overline J$ and $u\ge0$. Inserting \eqref{eq:Rholder} into \eqref{eq:Rbd} gives
$$
\E\big|R_J(u)\big|\le C\,(1+u)^{l}\int_J\frac{e^{-u^2/(2\sigma^2(t))}}{\sqrt{2\pi}\,\sigma(t)}\,\Hm^k(dt).
$$
Outside a small fixed cube at $0$, the variance gap makes this bound
$o(u^{-N}\Psi(u))$ for every $N>0$, including the whole contribution of the
faces with $0\notin\overline J$. On the cube there is a uniform $a>0$
such that $\|\Pi_I\beta(t)\|\ge a$. We claim that for any $s\in[0,k)$
\begin{equation}\label{eq:localneg}
\E\big[\|\nabla_I X(t)\|^{-s}\mid X(t)=u\big]=O(u^{-s}),\qquad u\to\infty,
\end{equation}
uniformly on the cube. Indeed, on $\{\|\nabla_I X(t)\|>au/2\}$ this follows from the
lower bound on the norm. On the ball of radius $au/2$, the distance from
the conditional mean is at least $au/2$, so that the conditional Gaussian density
is bounded by $C e^{-c u^2}$ there, since its covariance is uniformly
bounded and uniformly positive definite; moreover, the integral of $\|g\|^{-s}$ over
that ball is $O(u^{k-s})$. This proves \eqref{eq:localneg}.

For $l\ge2$, using \eqref{eq:localneg} with $s=p(l-1)$ in \eqref{eq:Rholder}
gives $O(u)$ for the conditional expectation, uniformly on the cube, and
Lemma~\ref{lem:posmom} gives the same bound for $l=1$.
The integral of the density in \eqref{eq:Rbd} over a face through $0$ is
$O(u^{1-2k}\Psi(u))$ by Lemma~\ref{lem:lap} and \eqref{eq:PhiExp}. Hence
\begin{equation}\label{eq:Ras}
\E|R_J(u)|=O(u^{2-2k}\Psi(u)),\qquad
\E|R(u)|=O(u^{-2j-2}\Psi(u)).
\end{equation}
In particular, the faces of dimension $k=j+2$ are the only ones that can contribute to
the curvature term at relative order $u^{-2}$.

\medskip\noindent
\textbf{Step 4: conclusion.} All the terms in \eqref{eq:decomp} are integrable by Steps 1--3, so that we
may take expectations in \eqref{eq:decomp} and add \eqref{eq:T1as}, \eqref{eq:T2as} and \eqref{eq:Ras}:
\begin{multline*}
\E V_j(A_u)=\sigma^{2j}(0)\left[2^{\,j-d}\sum_{|I|=j}\prod_{i\in I}\frac1{b_i}
+\sum_{|I|=j+1}\ang_I(b)\,\|b_I\|\prod_{i\in I}\frac1{b_i}\right]\\
\times\ \frac{\Psi(u)}{u^{2j}}\,\big[1+O(u^{-2})\big],
\end{multline*}
which is \eqref{eq:main} in view of Lemma~\ref{lem:cj}. Corollaries~\ref{cor:j0} and \ref{cor:jd1} are the
cases $j=0$ and $j=d-1$, with $c_0$ and $c_{d-1}$ as computed in Lemma~\ref{lem:cj}, and
Corollary~\ref{cor:jd} has already been obtained above. This finishes the proof of
Theorem~\ref{thm:main}. \qed

\begin{proof}[Proof of Theorem~\ref{thm:quant}]
We go through the proof of Theorem~\ref{thm:main} and keep track of the constants. For the flat terms,
use \eqref{eq:lapquant} and the uniform Mills bounds. Namely, Lemma~\ref{lem:lap} is applied with
$\theta_i=b_i/\sigma^2(0)$, $\delta=\min_i\inf_{Q}(-\sigma_i'/\sigma^3)$, $M=\sup_{Q}\|S''\|$, where
$S=1/(2\sigma^2)$, $\eta=\inf_{F\setminus Q}(S-S(0))$, and with $L$ a Lipschitz constant of $\sigma$ on $Q=Q_\varepsilon$.
For a level face, \eqref{eq:Psilim} and the Lipschitz bound for $1/\sigma$ give
$|f_\lambda(t)-f_0|\le L(\|t\|_1+\lambda^{-1})$ on the smaller cube used below.
After normalisation, the first term of \eqref{eq:lapquant} is $O(u^{-2})$.
The two remaining terms and the contributions of the faces with $0\notin\overline J$ are exponentially smaller.
Lemma~\ref{lem:expand} is applied with $\vartheta=(\sup_F\|C\|)^{1/2}$,
$a=-\beta(t)$ and $r=\|b_I\|/8$. On the smaller cube we have
$\|\beta(t)-b\|\le\|b_I\|/4$, so that $B(a,2r)$ lies in $B(-b,\|b_I\|/2)$.
For the $j$--dimensional strata on the level surface, use \eqref{eq:expand}, \eqref{eq:Psilim} and
\eqref{eq:lapquant}. The cube in those estimates may be smaller than $Q_\varepsilon$, but its side
length can be chosen from the stated bounds on $\sigma$, its derivatives and $b$. On $Q_\varepsilon$,
$\sigma(0)-\sigma(t)\ge\min_i\inf_{Q_\varepsilon}(-\sigma_i')\,\|t\|_1$, which gives the variance gap
outside the smaller cube when combined with the gap outside $Q_\varepsilon$. The angle functions are
determined by the coordinate faces, and their derivative bounds on the ball about $-b$ depend only on
$d,j,b$. Finally, the determinant lower bound and the norm upper bound for $C$ give uniform eigenvalue
bounds for its principal submatrices; together with the Hessian moment bounds they determine the
estimates in \eqref{eq:Rbd}--\eqref{eq:Ras}. Since there are only finitely many faces, multiplying the
resulting absolute errors by $u^{2j}/\Psi(u)$ proves \eqref{eq:quant} with the stated dependence.
\end{proof}

\section{Proof of Proposition~\ref{prop:shape}}\label{sect:shape}

\emph{(i) The size.} Put $\varsigma=\sigma(0)$. For $w>0$, one has
$$
\P\big(W_u>w\ \big|\ X(0)>u\big)=\frac{\bar\Phi\big((u+w/u)/\varsigma\big)}{\bar\Phi(u/\varsigma)}
\longrightarrow e^{-w/\varsigma^{2}},\qquad u\to+\infty,
$$
by \eqref{eq:mills}, since $\frac{u+w/u}\varsigma-\frac u\varsigma=\frac w{u\varsigma}$ and
$\frac u\varsigma\cdot\frac w{u\varsigma}=\frac w{\varsigma^2}$. Thus, under the conditional law given
$X(0)>u$, $W_u$ converges in distribution to the exponential law with mean $\varsigma^2$. As for the
moments, substitute $z=u/\varsigma+y\varsigma/u$ in
$$
\begin{aligned}
\E\big[(X(0)-u)_+^q\big]
&=\int_{u/\varsigma}^\infty(\varsigma z-u)^q\varphi(z)\,dz\\
&=\varphi(u/\varsigma)\frac{\varsigma^{2q+1}}{u^{q+1}}
\int_0^\infty y^q e^{-y-y^2\varsigma^2/(2u^2)}\,dy .
\end{aligned}
$$
Since $0\le1-e^{-y^2\varsigma^2/(2u^2)}\le y^2\varsigma^2/(2u^2)$, the last integral equals
$\Gamma(q+1)+O(u^{-2})$, and by \eqref{eq:mills}
$\varphi(u/\varsigma)\varsigma/u=\bar\Phi(u/\varsigma)[1+O(u^{-2})]$. Hence
$$
\E\big[(W_u)_+^{q}\big]=u^{q}\,\E\big[(X(0)-u)_+^{q}\big]
=\Gamma(q+1)\,\varsigma^{2q}\,\bar\Phi\Big(\frac u\varsigma\Big)\,\big[1+O(u^{-2})\big],
$$
which is \eqref{eq:momtail}; dividing by $\P(X(0)>u)=\bar\Phi(u/\varsigma)$ gives
$\E[W_u^q\,|\,X(0)>u]\to\Gamma(q+1)\varsigma^{2q}$.

\emph{(ii) The shape.} Let $\rho(t)=\cov\big(X(t),X(0)\big)/\varsigma^2$ and write
$$
X(t)=\rho(t)X(0)+\zeta(t),
$$
where $\zeta=\{\zeta(t),t\in F\}$ is a centred Gaussian field independent of $X(0)$ with $\zeta(0)=0$; the
field $\zeta$ is a.s.\ of class $\mathcal{C}^2$ in a neighbourhood of the origin, and so is $\rho$, since
$\rho(t)=\E X(t)X(0)/\varsigma^2$ and all the relevant moments are finite by the proof of
Lemma~\ref{lem:sigmaC1}. By \eqref{eq:covXgrad},
$$
\nabla\rho(0)=\frac{\E\big[\nabla X(0)X(0)\big]}{\varsigma^2}=\frac{\sigma(0)\nabla\sigma(0)}{\sigma^2(0)}
=\frac{\nabla\sigma(0)}{\sigma(0)}=-b .
$$
Fix $w>0$ and use the same residual field $\zeta$ for all $u$, i.e.\ set
$X_{u,w}(t)=(u+w/u)\rho(t)+\zeta(t)$ and write $A_u$ for its excursion set
$\{t\in F:X_{u,w}(t)\ge u\}$, which contains $0$ since $X_{u,w}(0)=u+w/u>u$. For each fixed $R>0$ we have
\[
u(X_{u,w}(v/u^2)-u)\longrightarrow w-\langle b,v\rangle
\]
uniformly on $\R_+^d\cap\overline B(0,R)$, almost surely. Indeed, this follows
from the Taylor expansion of $\rho$ and the bound
$|\zeta(v/u^2)|\le R u^{-2}\sup_F\|\nabla\zeta\|$.

Now let us localise the excursion set. By the Cauchy--Schwarz inequality,
$|\rho(t)|\le\sigma(t)/\varsigma\le1$, and on the complement of any neighbourhood of $0$ in $F$ the
upper bound is strictly less than $1$ by the uniqueness of the maximum and compactness.
Since $\sup_F|\zeta|<\infty$ a.s., the excursion set of $X_{u,w}$ is eventually
contained in a small fixed cube at $0$. In that cube one has
$1-\rho(t)\ge (\min_i b_i)\|t\|_1/2$ and
$|\zeta(t)|\le\sup_F\|\nabla\zeta\|\,\|t\|_1$. Thus, $X_{u,w}(t)\ge u$ implies,
for all sufficiently large $u$,
\[
0\le X_{u,w}(t)-u\le w/u-\tfrac14 u(\min_i b_i)\|t\|_1.
\]
In particular, $u^2 A_u$ lies in a fixed ball of radius greater than
$4w/\min_i b_i$. For $0<\eta<w$, the uniform convergence on that ball gives
$(w-\eta)\Simp(b)\subset u^2 A_u\subset(w+\eta)\Simp(b)$ eventually.
Radial scaling bounds the Hausdorff distance between either bounding
simplex and $w\Simp(b)$ by $\eta/\min_i b_i$, and the same bound holds for
$u^2 A_u$. Letting $\eta\downarrow0$ proves the almost sure convergence, and the proof of
Proposition~\ref{prop:shape} is complete.

\section{A numerical illustration}\label{sect:num}

Let us illustrate the main results by a concrete example. Let $F=[0,1]^d$ and $X(t)=\sigma(t)Y(t)$,
where $\sigma(t)=e^{-\langle b,t\rangle}$, $b_i>0$, and $Y$ is a stationary centred
Gaussian field with covariance $e^{-\|t-s\|^2/2}$. Since the spectral density
of $Y$ is Gaussian, its mean-square derivatives of every order have increment
variance $O(\|t-s\|^2)$. Hence Gaussian moment bounds and the Kolmogorov continuity
theorem give continuous versions of these derivatives, and integration along
coordinate segments identifies them with the sample derivatives.

For each $t$, the covariance matrix of $(Y(t),\nabla Y(t))$ is
$\operatorname{diag}(1,\Id_d)$. Since $(X(t),\nabla X(t))$ is a nonsingular
linear transform of this vector, $X$ satisfies the assumptions of
Theorem~\ref{thm:main} with $\sigma(0)=1$. Gaussian regression gives
\begin{equation}\label{eq:modelgrad}
\nabla X(t)\mid X(t)=u\ \sim N(-ub,\sigma^2(t)\Id_d).
\end{equation}

For $d=2$ and $b=(0.7,2.3)$, Lemma~\ref{lem:cj} gives
\[
\begin{aligned}
c_2&=(b_1b_2)^{-1}\simeq0.6211180,\\
c_1&=\tfrac12(b_1^{-1}+b_2^{-1})+\frac{\|b\|}{2b_1b_2}
\simeq0.9316770+0.7466345.
\end{aligned}
\]
In $c_1$, the first term is the contribution of the edges of $F$ and the
second one is that of the level curve. We use \eqref{eq:volFub} on $F$ and on
each of its four edges, and \eqref{eq:T2KR} for the level curve. In these
integrals, $t$ enters only through $\langle b,t\rangle$, so that we may use Gauss--Legendre
quadrature in the variable $u^2\langle b,t\rangle$ and Gauss--Hermite
quadrature for the expectation under \eqref{eq:modelgrad}.
Table~\ref{tab:values} gives the rescaled means $u^{2j}\E V_j(A_u)/\bar\Phi(u)$.

\begin{table}[htbp]
\centering
\begin{tabular}{r|rrrr}
$u$ & $j=2$ & $j=1$ & Edges & Level curve\\\hline
8   & 0.553198 & 1.606769 & 0.891455 & 0.715314\\
16  & 0.602389 & 1.659312 & 0.920993 & 0.738318\\
32  & 0.616309 & 1.673484 & 0.928962 & 0.744522\\
64  & 0.619908 & 1.677100 & 0.930996 & 0.746104\\
128 & 0.620815 & 1.678008 & 0.931506 & 0.746502\\
256 & 0.621042 & 1.678236 & 0.931634 & 0.746601\\\hline
Limit & 0.621118 & 1.678312 & 0.931677 & 0.746634
\end{tabular}
\caption{Rescaled means and the two contributions to $V_1$ for $b=(0.7,2.3)$.}
\label{tab:values}
\end{table}

Put $D_j(u)=u^2[u^{2j}\E V_j(A_u)/(c_j\bar\Phi(u))-1]$.
Table~\ref{tab:errors} gives $D_j(u)$ for two choices of $b$. The limits are
the second-order coefficients computed in Section~\ref{ss:second}; the
volume coefficient does not depend on $b$, whereas the boundary coefficient does.

\begin{table}[htbp]
\centering
\begin{tabular}{r|rr|rr}
 & \multicolumn{2}{c|}{$D_2(u)$} & \multicolumn{2}{c}{$D_1(u)$}\\
$u$ & $(0.7,2.3)$ & $(1,1)$ & $(0.7,2.3)$ & $(1,1)$\\\hline
128  & $-7.995425$ & $-7.995425$ & $-2.960495$ & $-2.895453$\\
256  & $-7.998856$ & $-7.998856$ & $-2.961261$ & $-2.896198$\\
512  & $-7.999714$ & $-7.999714$ & $-2.961452$ & $-2.896384$\\
1024 & $-7.999928$ & $-7.999928$ & $-2.961500$ & $-2.896431$
\end{tabular}
\caption{Rescaled relative errors in dimension two.}
\label{tab:errors}
\end{table}

For $d=3$, take $b=(0.7,2.3,1.1)$ and $j=1$. For $I=\{i,l\}$ and
$\{k\}=I^c$, the angle equals $\gamma_I(b)=(2\pi)^{-1}\arccos(-b_k/\|b\|)$.
The contribution of the coordinate edges to $c_1$ is $0.6931112$, whereas the
level curves on the faces indexed by $I=\{1,2\},\{1,3\},\{2,3\}$ contribute
$0.4752991$, $0.7076658$ and $0.2949038$, respectively.
Thus $c_1=2.1709799$.

The term $R$ in \eqref{eq:R} also contributes to the mean at finite $u$. To see this,
put $g=\nabla X(t)$ and let $P_g$ denote the orthogonal projection onto
$g^\perp$. Differentiating the covariance of $Y$ gives
$\E[Y''(t)\mid Y(t),\nabla Y(t)]=-Y(t)\Id_3$, and applying the product rule to
$X=\sigma Y$ yields
\[
\E[X''(t)\mid X(t)=u,\nabla X(t)=g]
=-u(\Id_3+bb^\top)-bg^\top-gb^\top.
\]
Multiplying on both sides by $P_g$ eliminates the last two terms. For $d=3$ and $j=1$, the sum
in \eqref{eq:R} has the single term $J=\Int F$, for which $\Theta_J\equiv1$ and $(d-j)\omega_{d-j}=2\pi$.
Taking the trace on $g^\perp$ in \eqref{eq:shape} and applying \eqref{eq:KR} gives
\begin{equation}\label{eq:3dremainder}
\E R(u)=\frac{u}{2\pi}\int_F
\E[2+\|P_{\nabla X(t)} b\|^2\mid X(t)=u]\,p_{X(t)}(u)\,dt.
\end{equation}
At $u=120$, the edge and face-curve terms of $T_1+T_2$, after
normalisation by $u^2/\bar\Phi(u)$, are $0.692966895$, $0.475201368$,
$0.707525792$ and $0.294843294$. The normalised contribution of
\eqref{eq:3dremainder} is $0.000012476$, so that
$u^2\E V_1(A_u)/\bar\Phi(u)\simeq 2.170549824$.
Under the conditional law \eqref{eq:modelgrad},
$g=-ub+\sigma(t)\xi$ with $\xi$ standard Gaussian in $\R^3$, and
the identity $P_g g=0$ gives $\|P_g b\|^2\le u^{-2}\sigma^2(t)\|\xi\|^2$.
Hence the conditional expectation in \eqref{eq:3dremainder} is
$2+O(u^{-2})$ uniformly in $t\in F$, and Lemma~\ref{lem:lap} yields
$u^4\E R(u)/\bar\Phi(u)\to 1/(\pi b_1b_2b_3)$. Thus, the curvature term
can indeed contribute at the order given by \eqref{eq:Ras}.

\section{Further results and open cases}\label{sect:open}

\subsection{Second-order terms}\label{ss:second}

Let us first consider the case $d=1$ and put $\varsigma=\sigma(0)$ and $\Psi(u)=\bar\Phi(u/\varsigma)$.
To find the second-order coefficient for the mean volume, put
$b=-\sigma'(0)/\varsigma$ and $\kappa=\sigma''(0)/\varsigma$.
The derivatives of $S=1/(2\sigma^2)$ at zero are
$S'(0)=b/\varsigma^2$ and $S''(0)=(3b^2-\kappa)/\varsigma^2$.
Substituting $t=v/u^2$ in \eqref{eq:volFub} and expanding the phase and
the Mills ratio gives, for fixed $v\ge0$ as $u\to\infty$,
\begin{equation}\label{eq:oneexpand}
\frac{\bar\Phi(u/\sigma(v/u^2))}{\Psi(u)}
=e^{-bv/\varsigma^2}
\left[1-\frac{1}{u^2}\left(bv+\frac{3b^2-\kappa}{2\varsigma^2}v^2\right)\right]
+o(u^{-2}).
\end{equation}
For the integration, write
$\bar\Phi(z)=\varphi(z)z^{-1}m(z)$. Integration by parts gives
$m(z)=1-z^{-2}+O(z^{-4})$, so that on the local interval
$|m(u/\sigma(t))/m(u/\varsigma)-1|\le C(u^{-2}\|t\|_1+u^{-4})$.
The mean value estimate in Lemma~\ref{lem:lap} bounds the difference of
the exponential phase factors. After rescaling to $v$, these bounds
dominate the difference quotient in \eqref{eq:oneexpand} by a quadratic
polynomial times $e^{-\delta v}$, whereas the contribution outside the interval
is exponentially small by the variance gap. Integrating, we obtain
\begin{equation}\label{eq:rhoone}
\frac{u^2\E V_1(A_u)}{c_1\Psi(u)}
=1+\frac{\rho_1}{u^2}+o(u^{-2}),\qquad
\rho_1=-\varsigma^2\left(4-\frac{\sigma''(0)}{\varsigma b^2}\right).
\end{equation}
Namely, the linear and quadratic terms in $v$ in \eqref{eq:oneexpand} give the
first and second moments of an exponential random variable with mean
$\varsigma^2/b$. If $\sigma(t)=\varsigma e^{-bt}$, then
$\rho_1=-3\varsigma^2$; for $\sigma(t)=\varsigma/(1+bt)$, the same formula
gives $\rho_1=-2\varsigma^2$.

In an arbitrary dimension $d$, take $\sigma(t)=\varsigma e^{-\langle b,t\rangle}$.
The substitution $v_i=u^2 b_i t_i$ in the volume integral gives the phase
$\frac{u^2}{2\varsigma^2}(e^{2r/u^2}-1)$, where $r=\sum_i v_i$, and the
normalised Gaussian tail ratio equals
\[
e^{-r/\varsigma^2}\left[1-\frac{r+r^2/\varsigma^2}{u^2}\right]+O(u^{-4})
\]
for each fixed $r$ as $u\to\infty$. Extending the integral from the
rescaled box to the positive orthant incurs an exponentially small error.
Under the leading normalised density in $v$, the variable $r$ has a gamma law with shape
$d$ and scale $\varsigma^2$, and its first two moments yield
\begin{equation}\label{eq:rhovol}
\frac{u^{2d}\E V_d(A_u)}{c_d\Psi(u)}
=1-d(d+2)\varsigma^2u^{-2}+O(u^{-4}).
\end{equation}
To bound the integrated remainder, expand on $r\le B\log u$ for a
sufficiently large fixed $B$; there the remainder is bounded by
$u^{-4}P(r)e^{-r/(2\varsigma^2)}$ for a fixed polynomial $P$.
On $r>B\log u$, the inequality $e^{2r/u^2}-1\ge 2r/u^2$ and the Mills
bounds give the required decay. The same calculation gives the edge
terms with shape parameter $1$.

For the level curve in the example of Section~\ref{sect:num},
Lemma~\ref{lem:expand} with $G(g)=\|g\|$ gives, uniformly on $F$,
\[
u^{-1}\E[\|\nabla X(t)\|\mid X(t)=u]
=\|b\|+\frac{\sigma^2(t)}{2\|b\|u^2}+O(u^{-4}).
\]
Under the leading density of the rescaled integral, $r=v_1+v_2$ has a
gamma law with shape $2$ and scale $1$. In the relative correction of
order $u^{-2}$, the expansion of $\sigma(t)^{-1}$ contributes $r$,
the phase contributes $-r^2$, and $\varphi(u)/(u\bar\Phi(u))$ contributes
$1$; the mean of $r-r^2+1$ equals $2-6+1=-3$. Adding the term from the
conditional gradient and the two edge terms, one gets
\begin{equation}\label{eq:rhobdry}
c_1\rho_1=-\frac32(b_1^{-1}+b_2^{-1})
+\left(\frac1{2\|b\|^2}-3\right)\frac{\|b\|}{2b_1b_2}.
\end{equation}
In particular, $\rho_1\simeq-2.961516$ for $b=(0.7,2.3)$ and
$\rho_1\simeq-2.896447$ for $b=(1,1)$, in accordance with Table~\ref{tab:errors}. The Taylor and
tail estimates used for \eqref{eq:rhovol} give an $O(u^{-4})$ relative remainder here as well. Under an
additional smoothness assumption, the expansion can be continued to any order.

\begin{proposition}\label{prop:series}
In addition to the assumptions of Theorem~\ref{thm:main}, suppose that the
covariance of $X$ is of class $\mathcal C^\infty$ on a neighbourhood of $(0,0)$.
Then for every $j=0,\dots,d$ and every integer $N\ge0$ there are constants
$a_{j,n}$, with $a_{j,0}=c_j$, such that
\[
\frac{u^{2j}\E V_j(A_u)}{\Psi(u)}
=\sum_{n=0}^N a_{j,n}u^{-2n}+O(u^{-2N-2}).
\]
\end{proposition}

\begin{proof}
By the variance gap estimates of Section~\ref{ss:mainproof}, it suffices
to integrate in a fixed small cube at the origin. For the flat terms
and the mean volume, the Mills ratio admits an expansion by successive
integrations by parts. Consider now a face $J=\relint F_I$ of
dimension $k\ge j+1$ and put $l=k-1-j$. By the Kac--Rice formula, its
curved contribution, in $T_2$ for $l=0$ and in $R$ for $l\ge1$, is an
integral of $u\,p_{X(t)}(u)$ times a conditional expectation given
$X(t)=u$. Put $g=\nabla X(t)/u$, $L=X''(t)/u$ and $L_I=X_I''(t)/u$. The function in the
expectation is $h_J(g)\|\Pi_I g\|$ for $l=0$, whereas for $l\ge1$ it equals
\[
\frac{\Theta_J(g)\|\Pi_I g\|}{(d-j)\omega_{d-j}}\,
e_l\!\left(-\frac{P_g L_I P_g}{\|\Pi_I g\|}\right),
\]
where $P_g$ projects the direction space of $J$ onto the orthogonal
complement of $\Pi_I g$. The matrix has an extra zero eigenvalue in the
direction $\Pi_I g$, which leaves $e_l$ unchanged. This expression is
polynomial in $L$ and smooth in $g$ on $\{\Pi_I g\ne0\}$. To see the latter
claim, express $\Theta_J$ by the Gaussian coordinates in
\eqref{eq:angleGauss}: if $V$ denotes the matrix of cone generators, then dividing
the spherical integral by the area of the normal sphere gives the
expectation of
$\mathbf 1_{\{z\ge0\}}\langle Vz/\|Vz\|,\hat n(g)\rangle^l$ for
$z\sim N(0,(V^\top V)^{-1})$. On compact subsets of $\{\Pi_I g\ne0\}$,
the least eigenvalue of $V^\top V$ is bounded away from zero, and the derivatives
in $g$ of the integrand with its Gaussian density are bounded by a
polynomial in $\|z\|$ times a fixed decaying Gaussian density. This
justifies the differentiation under the integral sign at every order.

Given $X(t)=u$, write $g=-\beta(t)+\epsilon C(t)^{1/2}\xi$ with
$\epsilon=u^{-1}$. Regressing on $(X(t),\nabla X(t))$ shows that the
conditional mean of $L$ is affine in $g$ and that its covariance is
$\epsilon^2$ times a matrix depending on $t$. All coefficients are
smooth in $t$, since the derivative covariances up to the Hessian are
derivatives of the covariance of $X$. The conditional moments of
polynomials in $L$ are polynomials in its conditional mean and
covariance, also when the latter is singular. Thus the conditional moment of each monomial in $L$ is polynomial in $g$ and $\epsilon^2$.
Multiplication by the corresponding geometric coefficients gives a finite sum
$\sum_r\epsilon^{2r}F_r(t,g)$ with $F_r$ smooth where $\Pi_I g\ne0$.

Now shrink the cube so that $-\beta(t)$ stays a fixed positive distance
from $\{\Pi_I g=0\}$, and expand the conditional expression in $g$ about
$-\beta(t)$ on $\{\|\xi\|\le c/\epsilon\}$, with $c>0$ fixed and
sufficiently small. Integration over this symmetric event removes
the odd Taylor terms in $\xi$, which gives an expansion in $\epsilon^2$
with smooth coefficients in $t$; all Gaussian moments used in the
expansion are finite. The contribution of the complement is
exponentially small uniformly in $t$. Indeed, for $l\ge1$, apply H\"older's
inequality to $\|X''/u\|^l$, $\|\nabla_I X/u\|^{-(l-1)}$ and the
indicator of the complement, choosing the exponent of the inverse power
so that the corresponding moment order is less than $k$, and then the
Hessian exponent sufficiently large to leave an exponent for the
indicator; the first two moments are bounded by \eqref{eq:localneg}
and Lemma~\ref{lem:posmom}. For $l=0$, the linear growth bound suffices.

Finally, we integrate the expansions against $e^{-u^2S(t)}$ with
$S=1/(2\sigma^2)$ and substitute $t=v/u^2$. The linear part of the
rescaled phase is $\langle\theta,v\rangle$. Fix the truncation order and
choose $B$ sufficiently large. The bound
$S(t)-S(0)\ge\delta\|t\|_1$ controls the integral on $\|v\|_1>B\log u$
at the required order, including any fixed polynomial factor.
On $\|v\|_1\le B\log u$, Taylor's formula for the phase and the smooth
coefficients gives polynomials in $v$ multiplied by integer powers
of $u^{-2}$, and the remainder is bounded by the next power of $u^{-2}$
times a polynomial in $\|v\|_1$ and an integrable decaying exponential.
After division by $u^{-2j}\Psi(u)$, the reciprocal Mills expansion, whose leading term is given by
\eqref{eq:PhiExp}, gives the factor
$u^{-2(k-1-j)}$ for the leading term on each $k$-dimensional level face,
whereas the corresponding factor for a flat term is of order one. Adding the
finitely many face terms gives the expansion in the assertion, and the proposition is proved.
\end{proof}

Interestingly enough, an expansion in even powers of $u^{-1}$ can fail under the assumptions
of Theorem~\ref{thm:main} alone. To see this, let $X=\sigma Y$ with $Y$ as in
Section~\ref{sect:num} and let
\[
-\log\sigma(t)=\langle b,t\rangle+c|t_1|^p,\qquad c>0,\quad 2<p<3 .
\]
The extension across $t_1=0$ is of class $\mathcal C^2$, and the
resulting field satisfies the assumptions of Theorem~\ref{thm:main}.
To compare its mean volume with the case $c=0$, differentiate the normal tail in \eqref{eq:volFub}
with respect to $c$. This gives $-t_1^p z\varphi(z)$, where
$z=u/\sigma(t)$. Now substitute $t=v/u^2$: dividing the rescaled
integrand by $\bar\Phi(u)$ and multiplying by $u^{2p-2}$ gives the
pointwise limit $-v_1^p e^{-\langle b,v\rangle}$. The Mills bounds and a
linear lower bound for the phase give an integrable majorant of the
form $C(1+\|v\|^p)e^{-\delta\|v\|}$, uniformly in the differentiation
parameter in $[0,c]$. Integrating over this interval and dividing by
$c_d=1/\prod_i b_i$ yields the relative correction
$-c\Gamma(p+1)b_1^{-p}u^{-(2p-2)}[1+o(1)]$, whose order lies strictly
between $u^{-2}$ and $u^{-4}$.

Now take $-\log\sigma(t)=\langle b,t\rangle+c t_1^2/
\log(e+1/|t_1|)$, where the added term is taken to be zero at $t_1=0$;
it is of class $\mathcal C^2$ there. In the differentiated integral,
use the factor $u^2\log u$. After rescaling and division by
$\bar\Phi(u)$, the limit integrand is
$-v_1^2 e^{-\langle b,v\rangle}/2$. Indeed, for $v_1\le u$ one has
$\log u/\log(e+u^2/v_1)\le1$, whereas for $v_1>u$ the exponential bound
absorbs $\log u$. Hence the relative correction to the exponential
model is $-c b_1^{-2}u^{-2}/\log u\,[1+o(1)]$, i.e.\ it is not even a power of $u^{-1}$.

\subsection{Other variance maxima}

Let us briefly discuss other configurations of the variance maximum. Suppose first that the
variance attains its global maximum at finitely many vertices and that at each of them every inward
coordinate derivative of $\sigma$ is strictly negative. Then the mean asymptotics of
Theorem~\ref{thm:main} hold with the sum of the local constants $c_j$ at
these vertices. Indeed, one applies the face estimates of Section~\ref{ss:mainproof}
on disjoint corner cubes, after a reflection of the coordinates where
needed; the complement of these cubes has a strict variance gap.

For a unique maximum at $t_0\in\Int F$, put $\varsigma=\sigma(t_0)$ and
assume $H=-\sigma''(t_0)/\varsigma\succ0$. In the regression on $X(t_0)$,
write $\rho(t)=\cov(X(t),X(t_0))/\varsigma^2$. By differentiating
$\sigma^2$, as in Lemma~\ref{lem:sigmaC1}, one has $\nabla\rho(t_0)=0$ and
\[
Q=-\rho''(t_0)=\Lambda(t_0)/\varsigma^2+H.
\]
Fix $w$ and put $X_{u,w}(t)=(u+w/u)\rho(t)+\zeta(t)$, where $\zeta$ is the
regression residual of $X$ on $X(t_0)$, so that $X_{u,w}$ has the law of $X$
given $X(t_0)=u+w/u$. Expanding $\rho$ to second order and $\zeta$ to first
order gives the locally uniform limit of $u\big(X_{u,w}(t_0+v/u)-u\big)$ as
$u\to\infty$, namely
$w+\langle G,v\rangle-\langle Qv,v\rangle/2$ with
$G=\nabla\zeta(t_0)\sim N(0,\Lambda(t_0))$. Completing the square,
the limiting superlevel set at zero for
$h=w+\langle G,Q^{-1}G\rangle/2>0$ is
\[
Q^{-1}G+\sqrt h\,\mathcal E_1,\qquad
\mathcal E_1=\{v:\langle Qv,v\rangle/2\le1\}.
\]
For $h<0$ the limiting set is empty. For $h>0$, take a ball whose
interior contains the ellipsoid; upper and lower quadratic superlevel
sets in this ball give the local Hausdorff convergence by the same
inclusions as in the proof of Proposition~\ref{prop:shape}.

This calculation suggests the mean coefficient
\begin{equation}\label{eq:interiorcandidate}
V_j(\mathcal E_1)\,\Gamma(j/2+1)\,\varsigma^j
\sqrt{\frac{\det Q}{\det H}}
\end{equation}
on the scale $u^{-j}\bar\Phi(u/\varsigma)$. Namely, at each $w\in\R$, the
density of $u(X(t_0)-u)$ divided by $\bar\Phi(u/\varsigma)$ tends to
$\varsigma^{-2}e^{-w/\varsigma^2}$; integrate the intrinsic volume of
the limiting ellipsoid against this weight, first in $w$ and then in
$G$. The Gaussian integral used in \eqref{eq:interiorcandidate} equals
\[
\E e^{\langle G,Q^{-1}G\rangle/(2\varsigma^2)}
=\det(\Id_d-Q^{-1/2}\Lambda(t_0)Q^{-1/2}/\varsigma^2)^{-1/2}
=\sqrt{\det Q/\det H},
\]
where the matrix inside the determinant is positive definite since $H\succ0$.
For $j=d$, one can compute the mean directly from \eqref{eq:volFub}:
the phase Hessian at $t_0$ is $H/\varsigma^2$, so that Laplace's method gives
$(2\pi)^{d/2}\varsigma^d/\sqrt{\det H}$, in accordance with
\eqref{eq:interiorcandidate}. For $j=0$, the coefficient $\sqrt{\det Q/\det H}$ also follows under Cheng's additional
hypotheses from \cite[Theorems~3.1 and~8.3]{dC24}, since at $t_0$ one has
$\E[X X'']=-\varsigma^2Q$ and $\Lambda+\E[X X'']=-\varsigma^2H$.
Under the assumptions here, the passage from the local limit to the mean for $0\le j<d$
requires bounds on the excursion outside this region and on the curvature contributions.
We leave this step open.

At a maximum in the relative interior of a face, assume strictly
negative inward normal derivatives and a negative definite tangential
Hessian of $\sigma$. The Taylor expansion then uses the scale $u^{-1}$
in the tangent space and $u^{-2}$ in the inward normal directions, and
the limit is quadratic plus a Gaussian linear term in the tangential
variables and linear in the inward normal variables.

If some first derivatives vanish at a vertex, the quadratic form on
the feasible cone in those coordinates determines whether a
second-order variance decrease is present. Note that negative diagonal
derivatives of order two can occur even if the variance decreases at
a higher order in some directions. For instance,
$-\log\sigma(t)=(t_1-t_2)^2+(t_1+t_2)^4$ on the two-dimensional positive
quadrant has a unique minimum at zero and positive diagonal second
derivatives, whereas the variance loss along $t_1=t_2$ is of fourth order. The
mean asymptotics for such anisotropic scalings remain open.

\begin{samepage}
\subsection*{Acknowledgements}
The first author was supported by EIMI (Leonhard Euler International Mathematical Institute, Saint
Petersburg), grant 075-15-2019-1620 as of 08/11/2019.

\subsection*{AI disclosure}
The authors independently obtained the leading asymptotics for the mean volume, surface area
and Euler--Poincar\'e characteristic. They used Claude Fable and ChatGPT Astra 6.2 in the proofs
of Theorem~\ref{thm:main} for the lower Minkowski functionals of orders $1\le j\le d-2$
and in part of the proof for the surface area. Selected steps were formally checked in Lean and Coq.
The formal proof files and the material from the AI-assisted checks are available from the authors
upon request. The authors take full responsibility for the results and proofs.
\par\end{samepage}


\end{document}